\documentclass[11pt,reqno,oneside]{amsart}
\usepackage[T1]{fontenc}
\usepackage{lmodern,amsmath,amssymb,mathtools}
\usepackage[letterpaper,textwidth=6.08in,textheight=8.88in,headheight=14pt,headsep=17pt,footskip=23pt,centering]{geometry}
\usepackage[expansion=false]{microtype}
\usepackage{xcolor}
\definecolor{ink}{RGB}{22,64,88}
\usepackage[colorlinks=true,linkcolor=ink,citecolor=ink,urlcolor=ink,bookmarksnumbered=true]{hyperref}
\hypersetup{pdfauthor={Chenxiao Tian},pdftitle={K-Stability of Matroid Base Polytopes and a Tensor Yau\textendash{}Tian\textendash{}Donaldson Correspondence},pdfsubject={Convex order, toric geometry and matroids}}
\usepackage{fancyhdr}
\fancypagestyle{plain}{\fancyhf{}\fancyfoot[C]{\small\thepage}}
\allowdisplaybreaks[2]
\newtheorem{theorem}{Theorem}[section]
\newtheorem{lemma}[theorem]{Lemma}
\newtheorem{proposition}[theorem]{Proposition}
\newtheorem{corollary}[theorem]{Corollary}
\theoremstyle{definition}
\newtheorem{definition}[theorem]{Definition}
\newtheorem{example}[theorem]{Example}
\theoremstyle{remark}
\newtheorem{remark}[theorem]{Remark}
\numberwithin{equation}{section}
\newcommand{\R}{\mathbb R}
\newcommand{\Z}{\mathbb Z}
\newcommand{\Q}{\mathbb Q}
\newcommand{\E}{\mathbb E}
\newcommand{\one}{\mathbf 1}
\newcommand{\U}{\mathrm U}
\newcommand{\DF}{\mathcal D}
\newcommand{\cB}{\mathcal B}
\newcommand{\cH}{\mathcal H}

\newcommand{\vol}{\operatorname{vol}}
\newcommand{\cx}{\preceq_{\rm cx}}
\newcommand{\barx}{\operatorname{bar}}
\newcommand{\arx}[1]{\href{https://arxiv.org/abs/#1}{arXiv:#1}}
\newcommand{\doiref}[1]{\href{https://doi.org/#1}{doi:#1}}
\makeatletter
\renewcommand{\@settitle}{%
  \begin{center}
  \large\bfseries\@title
  \end{center}}
\makeatother
\title[K-Stability of Matroid Base Polytopes]{K-Stability of Matroid Base Polytopes\\and a Tensor Yau--Tian--Donaldson Correspondence}
\author{Chenxiao Tian}
\date{}
\begin{document}
\begin{abstract}
We study uniform positivity of Donaldson's toric functional on matroid base polytopes, without a representability assumption. On arbitrary polytopes we characterize uniform positivity by a positive definite tensor solving a double-divergence equation. The tensor can be chosen smooth in the interior, with a Lipschitz extension by zero and all eigenvalues comparable to the distance to the boundary. For balanced rational polytopes with lattice measures we give a linear program with a certified error linear in the mesh size. A connected matroid with a base polytope of dimension $d>0$ is balanced and attains the sharp upper bound $1/(d+1)$ for the boundary quotient precisely when its normal-fan variety is $\mathbb{Q}$-Gorenstein and K-polystable. For connected split matroids with $\mathbb{Q}$-Gorenstein normal-fan varieties, we characterize K-polystability by the element inclusion probabilities of a uniformly random basis. The Tutte polynomial and the number of interior lattice points of $3P(M)$ determine such a matroid $M$ up to at most two isomorphism classes among all matroids. We classify the ambiguous pairs and show that their members have opposite K-stability behavior. Finally, we compute the optimal reduced constant on $\Delta(r,n)$ for $2\le r\le n-2$ with independent positive weights on the two facet families. Unless the weights are proportional to the facet heights, the unique extremizing ray modulo affine functions is generated by $\max_i x_i$ or $-\min_i x_i$.
\end{abstract}
\maketitle
\thispagestyle{plain}

\section{Introduction}

Delete from the twenty triples of a six-element set either $\{123,456\}$ or $\{123,145\}$. Ferroni and Schr\"oter \cite[Examples 2.2 and 2.6]{Faces} used these matroids to distinguish face enumeration from valuative data. Their base polytopes have the same Ehrhart polynomial. Their normal fans give Gorenstein toric Fano varieties with the same anticanonical Hilbert polynomial. Yet only the first admits a weak K\"ahler--Einstein metric. The obstruction is a first moment. Removing opposite caps preserves the center, whereas removing caps indexed by triples with a common element displaces it.

This example raises two questions. Which stability condition can be read from the rank function of an arbitrary matroid? When does it have geometric content beyond a test on a convex body? We use the normal fan of the base polytope throughout. This choice makes sense even if the matroid has no realization over any field.

\subsection{The functional}
For a finite matroid $M$ on $E$, write $r(S)$ for its rank function, $r=r(E)$, $n=|E|$ and $x(S)=\sum_{i\in S}x_i$. By the base polytope theorem \cite{Ed,GGMS},
\begin{equation}\label{base}
 P(M)=\operatorname{conv}\{\one_B:B\in\cB(M)\}
 =\{x\ge0:x(E)=r,\ x(S)\le r(S)\ \text{for all }S\subseteq E\}.
\end{equation}
Use the affine span of $P=P(M)$ and the difference lattice
$\Lambda=\operatorname{span}_{\R}(P-P)\cap\Z^E$. Thus $d=\dim P=n-c(M)$, where $c$ counts connected components, including singletons. We set aside points, which we declare stable, and take $d\ge1$. On $P$ and on each facet use volume in which the corresponding lattice has covolume one. Denote the resulting volume and boundary measures by $dx$ and $d\sigma$. Equivalently, $dx=|d\ell_F|\ d\sigma_F$ in coordinates transverse to a facet $F$ with primitive inward equation $\ell_F\ge0$. Put
\[
 V=\int_P dx,\quad S=\int_{\partial P}d\sigma,\quad
 \mu=dx/V,\quad \nu=d\sigma/S,\quad b=\barx(\mu).
\]
We write $\mu f=\int f\,d\mu$. The two normalizations used below are
\begin{equation}\label{func}
 L(f)=\nu f-\mu f,\qquad
 \DF(f)=S L(f)=\int_{\partial P}f\,d\sigma-\frac{S}{V}\int_P f\,dx .
\end{equation}
This is Donaldson's toric functional up to a positive normalization \cite{Don}. We use the convex convention throughout and distinguish this functional from the Donaldson--Futaki invariant of a test configuration with nonreduced central fiber \cite[Remark 3.4]{His}. For brevity a \emph{test} means a rational convex piecewise affine function on $P$. Slopes are measured in the dual lattice. Tests can involve arbitrarily fine subdivisions.

\begin{definition}\label{def}
A matroid is \emph{torically K-semistable} if $L(f)\ge0$ on tests and \emph{torically K-polystable} if moreover equality requires an affine test. We call it \emph{uniformly torically K-stable} if, for some $\epsilon>0$,
\begin{equation}\label{uniform}
 \DF(f)\ \ge\ \epsilon \int_P (f-f(b))\,dx
\end{equation}
on all tests. These terms refer to the indicated polytope and boundary measure.
\end{definition}

Both signs of affine functions are allowed. Thus even semistability forces $\barx(\nu)=b$, called \emph{balance}. Under balance set
\[
 I(f)=\int_P(f-f(b))\,dx,\qquad J(f)=\nu f-f(b),
\]
\[
 \kappa(P)=\inf_{f\ {\rm nonaffine}}\frac{\DF(f)}{I(f)},\quad
 \gamma(P)=\inf_{f\ {\rm nonaffine}}\frac{L(f)}{J(f)}
\]
with infima over tests, equivalently over nonaffine continuous convex functions by Section~\ref{analytic}. Subtracting a supporting plane at $b$ makes $f\ge0$ and $f(b)=0$. Both denominators are strictly positive for nonaffine continuous convex $f$. Since $J=L+I/V$,
\begin{equation}\label{constants}
 \gamma=\frac{\kappa}{S/V+\kappa}
\end{equation}
under balance. Indeed $\mu f-f(b)\le C J(f)$ by \eqref{basic} below, so that $\kappa>-S/V$ and the change of variables is increasing. In the toric convention of \cite[\S3.2]{His}, the reduced $J$-norm is
\[
 \inf_{\ell\ {\rm affine}}\big\{\mu(f+\ell)-\min_P(f+\ell)\big\}=I(f)/V .
\]
The lower bound follows by evaluation at $b$, with equality obtained by subtracting a supporting plane. Our $J(f)$ uses the boundary probability instead. Neither quotient is the algebraic stability threshold $\delta(X)$.

\subsection{Results and scope}
Let $\rho$ denote Euclidean distance to the relative boundary, using any fixed Euclidean coordinates in the affine span. Let $H:D^2f=\operatorname{tr}(HD^2f)$.

\begin{theorem}[Positive tensors for the toric functional]\label{main}
Let $P\subset\R^d$ be a full-dimensional compact polytope, $d\ge1$. Let $\mu=m\,dx$ and $\nu=\omega\,dA$ be probabilities on $P$ and its boundary, where $dx$ is Lebesgue measure and $dA$ is Euclidean surface measure. Suppose $m$ is smooth and positive on a neighborhood of $P$, and $0<c\le\omega\le C$ almost everywhere. Put $b=\barx(\mu)$. The following are equivalent.
\begin{enumerate}
\item There is an $\epsilon>0$ such that $\nu f-\mu f\ge\epsilon(\mu f-f(b))$ for every continuous convex $f$ on $P$.
\item There is a symmetric field $H$ smooth and positive definite in $P^\circ$, integrable on $P$, such that for every $f$ smooth on a neighborhood of $P$,
\begin{equation}\label{tensor}
 \int_P H:D^2 f\,dx=\nu f-\mu f .
\end{equation}
\item Such a field exists with a Lipschitz extension by zero, and with
\begin{equation}\label{regular}
 c_0\rho\,{\rm Id}\le H\le C_0\rho\,{\rm Id},\qquad
 |D^jH|\le C_j\rho^{1-j}\quad(j\ge1)
\end{equation}
in $P^\circ$. The constants may depend on the polytope, coordinates, both measures, the gap and the derivative order.
\end{enumerate}
If $\omega$ is smooth on each open facet, the field in (3) can be chosen smooth up to each open facet $F$, with one-sided expansion
\begin{equation}\label{trace}
 n_F^{\mathsf T}H(q)n_F=\rho(q)\,\omega(\pi_F q)+O(\rho(q)^2)
\end{equation}
locally uniformly over $\operatorname{relint}F$. Here $n_F$ is a unit normal and $\pi_F$ is orthogonal projection onto the facet plane. No field satisfying the two-sided bounds and vanishing on the boundary is differentiable relative to $P$ at a face of codimension at least two.
\end{theorem}

In distributions, \eqref{tensor} reads $\operatorname{div}\operatorname{div}(\one_P H)=\nu-\mu$, with the choice of volume understood. Testing across the boundary is essential. For lattice measures condition (1) is precisely \eqref{uniform}, by approximation. This gives a tensor analogue of the Yau--Tian--Donaldson correspondence for a linear equation with a positivity constraint. It imposes no Hessian integrability on $H^{-1}$. In fact the particular decay in \eqref{regular} precludes that extra condition when $d>1$ (Proposition~\ref{nonint}).

\begin{theorem}[Geometric specialization]\label{geo}
Let $M$ be connected, $n\ge2$, and let $X_M$ be the complex projective toric variety of the normal fan of $P(M)$. Assume $K_{X_M}$ is $\Q$-Cartier. Then $X_M$ is Gorenstein Fano. Write
\[
 v_e=c(M\setminus e),\qquad h=c(M\setminus e)+c(M/e).
\]
Here $h$ is independent of $e$. The following are equivalent.
\begin{enumerate}
\item $b=v/h$.
\item $M$ is torically K-semistable.
\item $M$ is uniformly torically K-stable, equivalently \eqref{tensor} has the solution in Theorem~\ref{main}.
\item $X_M$ is K-polystable for its anticanonical polarization.
\item $X_M$ admits a weak K\"ahler--Einstein metric.
\end{enumerate}
When these hold, $\kappa=h$ and $\gamma=1/(d+1)$.
\end{theorem}

The geometric equivalence uses Berman--Berndtsson and Berman \cite{BB,Ber}. We read the translation and index from minors. Theorem~\ref{onedilation} recognizes reflexivity from the number of interior lattice points one level above the proposed index. Conversely, for connected matroids the condition of balance and $\gamma=1/(d+1)$ characterizes precisely the K-polystable $\Q$-Gorenstein case (Corollary~\ref{saturation}). For connected split matroids we classify the possible fans and show that the vector of inclusion probabilities of a uniformly random basis detects K-polystability (Theorem~\ref{split}). Theorem~\ref{pairs} classifies every ambiguity left by all isomorphism-invariant valuations, even when the competing matroid is arbitrary. A $2$-sum illustrates the limits of the one-level test. For log pairs the failure can occur at any prescribed finite set of levels of the original polarization (Theorem~\ref{logpairs}).

Theorem~\ref{sharp} extends the calculation beyond the anticanonical setting. On $\Delta(r,n)$ with $2\le r<n/2$ and lattice boundary measure the unique minimizing ray modulo affine functions is generated by $\max_i x_i$. Its vertex values are constant. Even the entire family of convex lower roofs of heights on the bases misses the sharp constant by a positive amount. The proof treats both facet families with independent weights. Corollary~\ref{roof} determines exactly which lattice levels recover the optimum. Proposition~\ref{walls} proves a uniform gap if the normal directions of the walls are restricted to rank inequalities.

\subsection{Relation to earlier work}
Yau \cite[Problem~65]{Yau} asked for a stability criterion for the existence of K\"ahler--Einstein metrics on Fano manifolds. Using the generalized Futaki invariant of Ding and Tian \cite{DT}, Gang Tian introduced K-stability via special degenerations and proved a necessary condition for existence, called weak K-stability in \cite[Definition~1.1 and Theorem~1.2]{Tian97}. Donaldson \cite[\S2.1]{Don} formulated K-stability for polarized varieties using test configurations.

For smooth Fano manifolds the Yau--Tian--Donaldson theorem identifies K\"ahler--Einstein existence with K-polystability. For the implication from stability to existence see Chen--Donaldson--Sun \cite{CDSI,CDSII,CDSIII} and Tian \cite{Tian15}. The three papers of Chen--Donaldson--Sun treat, in order, smooth approximation of metrics with cone singularities, limits at cone angles below $2\pi$, and the passage to angle $2\pi$. Their term K-stability allows equality for product configurations, as explained after Definition~2 in \cite[\S5]{CDSIII}. For the converse, Berman \cite[Theorem~1.1]{Ber} also allows singular $\Q$-Fano varieties.

The analogy in Theorem~\ref{main} concerns the passage from a stability inequality to a positive solution of a differential equation. Even on a smooth toric variety, interpreting $H$ as the inverse Hessian of a symplectic potential requires an additional integrability condition. Our equation tests $H$ against Hessians, and Proposition~\ref{nonint} shows why this condition is incompatible with the estimates in \eqref{regular} when $d>1$.

Donaldson \cite[\S\S5.2, 7.2, especially (4a)]{Don} posed the positive-tensor problem and developed the compactness argument underlying necessity. Legendre \cite[Theorem 1.1 and Proposition 1.3]{Leg} treats labeled simple polytopes with the boundary conditions of toric almost K\"ahler geometry. Simplicity is restrictive here. Simple matroid polytopes are products of simplices \cite{NO}. The convex-order perspective on toric functionals appears in Sz\'ekelyhidi \cite{Sze}. Strassen's theorem \cite{Str} yields martingales, and Bo{\l}botowski--Bouchitt\'e \cite[\S4.1]{BoB} obtain positive semidefinite matrix measures for Hessian duality. Our contribution in Theorem~\ref{main} concerns the density, quantitative coercivity and boundary regularity on possibly nonsimple polytopes. Proposition~\ref{vertex} explains the obstruction to differentiability of any continuous positive semidefinite solution at a nonsimple vertex for constant facet densities. The proof of Theorem~\ref{main} separates a collar and then transports a compactly supported remainder using finitely many interior sites.

The geometry in Section~\ref{antican} uses known structure of braid cones and Gorenstein matroids \cite{HM,LM}. The low-rank Gorenstein lists already appear in \cite[Theorems 7.1 and 7.2]{LM}. Our split classification uses Joswig--Schr\"oter \cite{JS} and B\'erczi et al.\ \cite{BKS}. Ferroni--Schr\"oter \cite{FS,Faces,Universal} explain the forward valuative coincidence of the pairs. The inverse question in Section~\ref{limits} asks which other matroids can share their data. Hyperplane arrangements with a chosen realization lead to a different log pair on projective space \cite{Fuj,dBP}. Here $X_M$ depends only on the abstract matroid.

\section{From uniform positivity to a tensor}\label{analytic}

Use the data of Theorem~\ref{main}, in coordinates of covolume one in the lattice case. In this section $J(f)=\nu f-f(b)$ and $L(f)=\nu f-\mu f$. Under balance the first condition is equivalent to $L\ge\gamma J$ for some $0<\gamma<1$, since $J=L+\mu f-f(b)$. Either form forces balance by testing both signs of every affine function.

\subsection{Normalization and compactness}
On a rational polytope every continuous convex function is a uniform limit of rational tests. Indeed, the function is the supremum of its affine minorants by separation of its closed epigraph. A finite maximum suffices to a given accuracy by compactness, and the coefficients can be perturbed to rationals. A finite maximum can also be smoothed on all of $\R^d$ by convolution. Non-strict linear inequalities in the function values with continuous functionals therefore pass between the smooth, continuous and rational piecewise affine classes.

Suppose balance holds. Subtract a supporting plane at $b$ and call the resulting function normalized. Write $D=\operatorname{diam}P$. For $y\in P^\circ$ let $h_F(y)$ denote Euclidean distance to the supporting plane of $F$. Polar integration about $y$ uses
\begin{equation}\label{polar}
 x=(1-u)y+uz,\quad z\in F,\quad
 dx=h_F(y)u^{d-1}\,du\,dA(z).
\end{equation}
For normalized $f$, convexity gives $f((1-u)b+uz)\le u f(z)$. Thus with $P_a=b+a(P-b)$,
\begin{equation}\label{basic}
 \mu f\le C J(f),\qquad
 \int_{P\setminus P_a} f\,d\mu\le C(1-a)J(f),\qquad
 \sup_{P_a} f+\operatorname{Lip}_{P_a} f
 \le C(1-a)^{-d-1}J(f).
\end{equation}
For the last bound, balls of radius $(1-a)\rho(b)/2$ about points of $P_a$ are interior. Use the mean inequality on balls and then bound difference quotients on balls of half that radius. The lower bound for $m$ permits the use of Lebesgue averages here. Throughout this section $C$ may change from line to line.

Suppose (2) of Theorem~\ref{main} holds. Testing affine functions gives balance. Smooth convex approximation gives $L\ge0$. If no uniform gap exists, take smooth normalized convex $f_j$ with $J(f_j)=1$ and $L(f_j)\to0$. By \eqref{basic} a subsequence converges locally uniformly in $P^\circ$. On each compact interior ball, positivity of $H$ gives $\int\Delta f_j\to0$. All entries of the positive semidefinite Hessians then tend to zero in distributions on the interior. The limit is affine, hence zero by normalization. The collar estimate in \eqref{basic} gives $\mu f_j\to0$, contradicting $\mu f_j\to1$. This proves (2)$\Rightarrow$(1), even with just a locally uniform positive lower bound on $H$.

\subsection{Separating a thin boundary layer}
Assume $L\ge\gamma J$ with $\gamma>0$. Choose a closed ball $B\Subset P^\circ$ and a smooth probability density $\psi$ supported in $B$ with positive definite covariance. Let $\chi$ be a smooth cutoff between zero and one, equal to one for $\rho\le\eta/2$ and zero for $\rho\ge\eta$ on $P$. Such a cutoff follows, for example, by combining separate cutoffs in the affine distances to the facets. Here $\eta>0$ will be small.

For $x$ with mass $\chi\,d\mu$, draw $y$ from $\psi$ and write $x=(1-u)y+uz$ as in \eqref{polar}. Send $x$ to $y$ and $z$ with probabilities $1-u$ and $u$. This preserves the conditional mean. More explicitly, integrate over $y\in B$, $z\in\partial P$, $0<u<1$, with joint density
\begin{equation}\label{shellweight}
 w(y,z,u)=\psi(y)h_F(y)u^{d-1}\chi((1-u)y+uz)m((1-u)y+uz)
\end{equation}
against $dy\,dA(z)\,du$, using $z\in F$. Write $\tau$ for the resulting interior measure and $\nu_1$ for the boundary measure. Their densities are obtained by integrating $(1-u)w$ and $uw$ respectively over the other variables. In particular $\tau$ is smooth with compact interior support.

The distance $\rho$ is the minimum of the affine facet distances on $P$, hence concave. On the support of $w$, $(1-u)\min_B\rho\le\eta$. Boundedness of the factors in \eqref{shellweight} gives $\nu_1\le C\eta\nu$ and $\tau(P)\le C\eta$. By \eqref{basic}, for normalized convex $f$,
\begin{equation}\label{cost}
 0\le(\tau+\nu_1-\chi\mu)f\le C\eta J(f).
\end{equation}
Here $\chi\mu$ denotes multiplication of a measure by a function. With $\eta$ sufficiently small, define
\[
 \lambda=(1-\chi)\mu+\tau,\qquad \beta=\nu-\nu_1.
\]
These measures are positive, have the same mass and first moments, and satisfy
\begin{equation}\label{remaining}
 (\beta-\lambda)f\ge \tfrac12\gamma J(f).
\end{equation}
The source $\lambda$ has a smooth density $l$ supported in a compact subset of $P^\circ$.

\subsection{A finite interpolation of the remaining source}
Cover $\operatorname{supp}l$ by interiors of finitely many small simplices of diameter at most $\xi$ in a fixed larger compact subset of $P^\circ$. Take a smooth subordinate partition of unity. Multiplying each partition function by the corresponding affine barycentric coordinates gives nonnegative smooth weights $p_i$ associated to vertices $v_i$, with
\[
 \sum_i p_i(x)=1,\qquad \sum_i p_i(x)v_i=x
 \quad(x\in\operatorname{supp}l).
\]
The products $l p_i$ extend smoothly by zero. Set $m_i=\int p_i\,d\lambda$ and discard zero masses. By \eqref{basic} and \eqref{remaining}, for $\xi$ small enough,
\[
 \alpha=\sum_i m_i\delta_{v_i},\qquad
 \alpha f-\lambda f\le C_\eta\xi J(f),\qquad \alpha\cx\beta .
\]
Here $\alpha\cx\beta$ denotes comparison on continuous convex functions for finite positive measures of the same mass and first moments. Choose $\xi$ so that $(\beta-\alpha)f\ge(\gamma/4)J(f)$.

For clarity, the finite-source part of Strassen's theorem has a short proof. The vectors
$\big(\int q_i(z)(1,z)\,d\beta(z)\big)_i$, with $q_i\ge0$ and $\sum q_i=1$, form a compact convex set by weak-star compactness. Its support function on a tuple of affine forms $a_i$ is $\int\max_i a_i\,d\beta$. This dominates $\sum m_i a_i(v_i)$ by convex order. Separation yields probabilities $K_i=q_i\beta/m_i$ of means $v_i$ with $\sum m_i K_i=\beta$. Consequently
\begin{equation}\label{kernel}
 d\pi(x,z)=\sum_i l(x)p_i(x)\,dx\,K_i(dz)
\end{equation}
has marginals $\lambda,\beta$ and conditional mean $\E[z\mid x]=x$. Each $K_i$ has a bounded surface density $k_i$ because $m_i K_i\le\beta\le\nu$.

We can require the allocations $q_i$ to be bounded below by positive constants and smooth on each open facet. Write $M_0=\beta(P)$ and $b_\beta=M_0^{-1}\int z\,d\beta$. First move the sites to $v_i'=(v_i-\delta b_\beta)/(1-\delta)$. They stay in a fixed interior compact set for small $\delta>0$, and their weighted first moment is unchanged. By \eqref{basic} the extra cost on normalized functions is at most $C\delta J(f)$. Thus $\sum m_i\delta_{v_i'}\cx\beta$. Apply separation there and replace the resulting allocations $q_i'$ by $(1-\delta)q_i'+\delta m_i/M_0$. This restores the original moments and gives a positive lower bound.

On each facet extend this probability vector by $(m_i/M_0)_i$ outside the facet in its affine span, and mollify. The approximations $\tilde q_i$ sum to one, retain a common positive lower bound, and converge in $L^1(\beta)$ by boundedness of the density. For $d=1$ no smoothing is needed. With $u(z)=(1,z)^{\mathsf T}$, put
\[
 G_0=\int uu^{\mathsf T}\,d\beta,\qquad e_i=m_i u(v_i)-\int u\tilde q_i\,d\beta.
\]
The matrix is positive definite because the support spans affinely. Adding $e_i^{\mathsf T}G_0^{-1}u(z)$ to $\tilde q_i$ restores all moments and preserves their pointwise sum since $\sum e_i=0$. These corrections are uniformly small. In particular $k_i$ is smooth on open facets whenever $\omega$ is, since $\nu_1$ has that regularity by \eqref{shellweight}.

\subsection{The field and its estimates}
For a vector $p$ write $p^{\otimes2}=pp^{\mathsf T}$. Let
$G(u,s)=\min(u,s)(1-\max(u,s))$. Define two positive matrix measures by integrating rank-one tensors along line segments,
\begin{align}
 H_1\,dx&=\int w(y,z,u)G(u,s)(z-y)^{\otimes2}
 \delta_{(1-s)y+sz}\,dy\,dA(z)\,du\,ds,\label{h1}\\
 H_2\,dx&=\int (1-s)(z-x)^{\otimes2}
 \delta_{(1-s)x+sz}\,d\pi(x,z)\,ds .\label{h2}
\end{align}
The parameters $s,u$ range over $(0,1)$. The notation for the densities is justified below. For $g\in C^2[0,1]$,
\[
 (1-u)g(0)+ug(1)-g(u)=\int_0^1 G(u,s)g''(s)\,ds .
\]
Hence \eqref{h1} pairs with $D^2f$ to give $(\tau+\nu_1-\chi\mu)f$. Taylor's formula with integral remainder and the conditional mean in \eqref{kernel} give $(\beta-\lambda)f$ from \eqref{h2}. Adding proves \eqref{tensor}.

Here are the regularity details. Set $t=1-s$ and change the interior endpoint to $p=(q-(1-t)z)/t$ for output point $q$. Each density has the form
\begin{equation}\label{kernelest}
 \int_{\partial P}\int_0^1 t^{-d}
 A\big((q-(1-t)z)/t,z,t\big)\,dt\,dA(z).
\end{equation}
The respective amplitudes are
\[
 \begin{aligned}
 A_1(p,z,t)&=(z-p)^{\otimes2}\int_0^1 w(p,z,u)G(u,1-t)\,du,\\
 A_2(p,z,t)&=t(z-p)^{\otimes2}\sum_i l(p)p_i(p)k_i(z).
 \end{aligned}
\]
In either case the first variable is supported in a fixed compact set $K\Subset P^\circ$ and $|D_p^j A|\le C_j t$, since $G(u,1-t)\le t$. Where the integrand contributes,
\[
 \rho(q)/D\le t\le \rho(q)/\min_K\rho,\qquad |z-q|\le Dt .
\]
Indeed $q=tp+(1-t)z$ and $\rho$ is concave. The area of the relevant part of the boundary is $O(t^{d-1})$, also for $d=1$ with counting measure. Differentiation under the integral on interior compact sets now gives
\[
 |D^j H_i(q)|\le C_j \int_{\rho(q)/D}^{\rho(q)/\min_K\rho}t^{-j}\,dt
 \le C'_j\rho(q)^{1-j}.
\]
This proves smoothness, the upper bound, and Lipschitz continuity of the zero extension.

The lower bound comes entirely from $H_1$. For fixed $y,z$, restrict $1-u$ to $[\eta/(8D),\eta/(4D)]$. There $\chi=1$, and
$G(u,s)\ge\min(u,1-u)s(1-s)$. Thus $\int wG\,du\ge c_\eta\psi(y)h_F(y)s(1-s)$. Now hold $y$ fixed and change $(z,s)$ to $q$ by \eqref{polar}. The factor $h_F(y)$ cancels. As $z-y=(q-y)/s$ and $1-s\ge\rho(q)/D$, we obtain
\[
 H_1(q)\ \ge\ c_\eta\int_B\psi(y)s^{-d}(1-s)(q-y)^{\otimes2}\,dy
 \ \ge\ c'_\eta\rho(q)\operatorname{Cov}_\psi(y).
\]
Here $s=s(q,y)$ and the exceptional directions have measure zero. Near $y=q$, $s\ge |q-y|/D$ bounds the singularity by $O(|q-y|^{2-d})$. The lower bound holds everywhere by continuity. This proves (1)$\Rightarrow$(3), and (3)$\Rightarrow$(2) is immediate.

\subsection{The first boundary jet}
Assume now that $\omega$ is smooth on open facets. Hold $p\in K$ fixed in \eqref{h1}--\eqref{h2}. Near a compact subset of the open facet $F$ the endpoint belongs to $F$ for every $p\in K$. Indeed the exit parameter is
\[
 t=\min_G h_G(q)/h_G(p)=h_F(q)/h_F(p),\qquad
 z=(q-tp)/(1-t),
\]
since the other facet distances stay uniformly positive. By \eqref{polar}, the two densities are then
\[
 H_i(q)=\int_K \frac{A_i(p,z,t)}{(1-t)^{d-1} h_F(p)}\,dp .
\]
All arguments range over compact sets of smoothness, including at $t=0$ from the interior. In particular
\[
 \int_0^1 wG(u,1-t)\,du
 =t\int_0^1 uw\,du-\int_{1-t}^1 (u-1+t)w\,du ,
\]
where the last term is smooth and $O(t^2)$. Contracting with $n_F$ twice contributes $h_F(p)^2$. Since $z=\pi_F q+O(\rho(q))$ and $t h_F(p)=\rho(q)$, the coefficients of $\rho(q)$ are exactly the surface densities of $\nu_1$ and $\sum_i m_i K_i=\beta$ at $\pi_F q$. This proves \eqref{trace}. At any point common to distinct facets a relative derivative would annihilate both tangent hyperplanes, since the feasible segments in each facet span its tangent hyperplane. It would be zero, contrary to the lower bound on a segment to an interior point, by concavity of $\rho$. This finishes Theorem~\ref{main}.

The dependence on the boundary weights is necessary. On the unit square with $\mu=dx$ assign density $a$ to the two vertical edges and $b'=1/2-a$ to the horizontal ones, with $0<a<1/2$. The diagonal matrix with entries $a x(1-x)$ and $b'y(1-y)$ satisfies (2) by direct integration. Testing any solution on $x^2/2$ yields $\int H_{11}=a/6$. Since $\int\rho=1/6$, the constant $c_0$ in (3) is at most $a$.

\subsection{Face behavior and the integrability issue}
A variant retains positive tangential directions along every face. Choose any inward affine defining functions $\ell_F$ and use one vector $u$ in each edge direction of $P$, and put
\[
 G_P=\sum_u u^{\otimes2}\prod_{F:\,d\ell_F(u)\ne0}\ell_F .
\]
For a matroid these directions are roots $e_i-e_j$. On the relative interior of a face, the surviving terms have directions in its tangent space and include all its edge directions. Thus the image there is exactly the tangent space. In particular $G_P n_F=0$ on each facet, with $n_F$ the unit outward normal.

\begin{proposition}\label{facefield}
Under condition (1) of Theorem~\ref{main}, \eqref{tensor} also has a Lipschitz solution, smooth and positive definite in the interior, whose image at every point is the tangent space of its minimal face.
\end{proposition}
\begin{proof}
Twice integrating by parts gives
$\int G_P:D^2 f\,dx=\int_P g f\,dx+\int_{\partial P} k f\,dA$
with $g=\operatorname{div}\operatorname{div}G_P$ and $k=-n_F\cdot\operatorname{div}G_P$. All densities are bounded. By \eqref{basic} the absolute value is at most $C J(f)$ on normalized convex functions. For small $\delta>0$ the measures $\nu'=\nu-\delta k\,dA$ and $\mu'=\mu+\delta g\,dx$ are positive, have equal mass $M'$ and equal first moments by testing affine functions. Their difference still dominates $(\gamma/2)J$. With $b'$ their normalized barycenter, $\nu' f/M'-f(b')\le C J(f)$ for old normalized $f$, by nonnegativity and $\nu'\le C'\nu$. Both sides are affine invariant. Apply Theorem~\ref{main} to the new probabilities, multiply the tensor by $M'$ and add $\delta G_P$.
\end{proof}

\begin{proposition}\label{nonint}
If $d\ge2$, a tensor satisfying both bounds in \eqref{regular} cannot have $H^{-1}=D^2u$ on $P^\circ$ for a $C^2$ function $u$.
\end{proposition}
\begin{proof}
Translate a short fixed segment in the interior of a facet normally inward by $t>0$. On the resulting thin strip $\rho=t$. In the normal direction $u_{nn}\le1/(c_0 t)$, so integration twice from a fixed positive depth bounds $u$ uniformly on the strip. In the unit direction of the segment $u_{\tau\tau}\ge1/(C_0t)$. The average of the two endpoint values minus the midpoint value is then at least the squared segment length divided by $8C_0t$, a contradiction.
\end{proof}

\begin{example}[Two kinds of solution on a simplex]\label{simplexfield}
On the standard simplex with lattice measures, in coordinates $x_1,\ldots,x_d$, set $x_0=1-\sum_{i=1}^d x_i$. In addition to the field of \eqref{regular} there is an explicit integrable solution in the Hessian sense,
\[
 H_{ij}=\frac{1}{S}(x_i\delta_{ij}-x_i x_j),\qquad
 H^{-1}=D^2\left(S\sum_{i=0}^d x_i\log x_i\right),\quad 1\le i,j\le d .
\]
Indeed the divergence of $S H$ has entries $1-(d+1)x_i$. Its negative normal flux is the lattice boundary density on every facet, while its divergence is $-d(d+1)=-S/V$. Since $H$ kills each facet normal, two integrations by parts give \eqref{tensor}. Inversion follows by multiplying the two matrices. On a positive-dimensional face this solution retains the tangential directions, as anticipated by Proposition~\ref{facefield}.
\end{example}
\begin{proposition}[A vertex obstruction]\label{vertex}
Assume the boundary density is a positive constant on each facet. A continuous positive semidefinite solution of \eqref{tensor} cannot be differentiable relative to $P$ at a nonsimple vertex. For the lattice measures of a matroid base polytope, a positive semidefinite solution smooth up to the boundary exists exactly for products of simplices.
\end{proposition}
\begin{proof}
On the open part of a facet use inward distance $t$ and tangential coordinates $y$. Test with $\varepsilon\phi(y)\chi(t/\varepsilon)$, where the smooth functions have compact support in the facet chart and on the real line, respectively. The right side tends to zero. On the left only the normal second derivative survives, with limit
$-\chi'(0)\int\phi(y)n^{\mathsf T}H(y,0)n\,dy$ for outward unit normal $n$. Thus $Hn=0$ along the closed facet by positivity and continuity. At a vertex $v$ the incident normals span, so $H(v)=0$.

Suppose $H(v+w)=A(w)+o(|w|)$ with $A$ linear. Test with $\phi((x-v)/\varepsilon)$ for $\phi\in C_c^\infty(\R^d)$ and divide by $\varepsilon^{d-1}$. The rescaled polytope agrees locally with the tangent cone $C$ for small $\varepsilon$. The volume term vanishes and the limit is
\[
 \int_C A:D^2\phi\,dw=\sum_i\omega_i\int_{F_i(C)}\phi\,dA_{\rm surf},
\]
where $i$ ranges over incident facets. Since $A(w)n_i=0$ on the $i$th cone facet, linearity gives $A(w)n_i=b_i(n_i\cdot w)$ on the whole space for some vector $b_i$. Integrating twice on the cone gives $-n_i\cdot\operatorname{div}A=-n_i\cdot b_i=\omega_i>0$. Symmetry yields
$(n_j\cdot b_i)n_i=(n_i\cdot b_j)n_j$.
Distinct incident normals are nonparallel, hence all off-diagonal pairings vanish. The normals are linearly independent, proving simplicity at $v$.

By \cite[Theorem B]{NO} a simple matroid polytope is a product of simplices on disjoint coordinate blocks, up to fixed coordinates and dualizing blocks. Each simplex has the polynomial solution above. The block construction in Proposition~\ref{direct} below gives one on the product.
\end{proof}
\section{Finite certificates and direct sums}\label{lp}

We return to the lattice measures of \eqref{func}. Balance is decidable by exact simplex integration. If it fails, an affine function with rational coefficients certifies instability. Suppose it holds. The following estimates turn the analytic criterion into finite tests using only the polytope.

\begin{theorem}[A certified linear program]\label{lpthm}
Let $P$ be balanced and rational, with lattice measures. In lattice coordinates translated to $b=0$, choose rational $R>0$ with $[-R,R]^d\subset P$. Set
\[
 M_1=(S/V)\max_F\ell_F(0),\qquad B_1=M_1/(d+1).
\]
For $0<a<1/2$ rational, use rational triangulations of $P$ and its facets of maximum $\ell_\infty$ diameter at most $aR/(2d)$. The rational linear program \eqref{upper} below has value $T$ satisfying
\begin{equation}\label{lprate}
 T-\big[2M_1+2B_1(1+B_1)\big]a\le\gamma(P)\le T .
\end{equation}
It gives a terminating sign test whenever $\gamma(P)\ne0$.
\end{theorem}
\begin{proof}
Put $F_t=(1-t)\nu+t\delta_0-\mu$. The largest $t$ with $F_t f\ge0$ on continuous convex functions is $\gamma$. Replace volume on each simplex by its mass at its centroid to get $\mu^-$. Split boundary mass on each boundary simplex equally among its vertices to get $\nu^+$. Jensen gives $\mu^-\cx\mu$ and $\nu\cx\nu^+$. See also \cite{JP} for quantization preserving convex order. Use the program
\begin{equation}\label{upper}
 T=\max\{t\le1:\ \mu^-+t_-\delta_0\cx (1-t)\nu^++t_+\delta_0,\
 t=t_+-t_-,\ t_\pm\ge0\}.
\end{equation}
Convex order here is a nonnegative matrix with specified marginals and row first moments, as in the separation proof in Section~\ref{analytic}. The constraints are rational and linear, $\gamma$ is feasible, and the objective is bounded. In particular $T\ge\gamma$.

For normalized $f$ put $f_q(x)=f(qx)$. Since $h_F(0)dA=\ell_F(0)d\sigma_F$, cone integration gives
\[
 \mu f\le B_1J(f),\quad
 \int_{P\setminus qP} f\,d\mu\le M_1(1-q)J(f)
 \quad (0<q\le1).
\]
Hence $1-T\le1-\gamma\le B_1$. If $\|u\|_\infty\le R/(2d)$, then $u+(1-1/(2d))P\subseteq P$. Jensen at its centroid gives $f(u)\le(1-1/(2d))^{-d}\mu f\le2\mu f$.

Write $r_0=1-a$. For a boundary simplex with vertex $v$ and point $y$, and a volume simplex with centroid $z$ and point $x$, use
\[
 r_0 v=r_0 y+a\,\frac{r_0(v-y)}a,\qquad
 r_0^2 x=r_0(r_0 z)+a\,\frac{r_0^2(x-z)}a.
\]
The last points in both convex combinations lie in the small cube just considered. Integrating the resulting inequalities gives
\[
 \nu^+ f_{r_0}\le r_0\nu f+2a\mu f,\qquad
 \mu f_{r_0^2}\le r_0\mu^- f_{r_0}+2a\mu f.
\]
Changing variables and discarding the dilation factor gives $\mu f_{r_0^2}\ge\mu f-2aM_1J(f)$. Also $\mu^- f_{r_0}\ge r_0\mu^- f_{r_0}$ by nonnegativity. Testing the program on $f_{r_0}$ now yields
\[
 0\le (1-T)\nu^+ f_{r_0}-\mu^- f_{r_0}
 \le F_T f+[2M_1+2B_1(1+B_1)]aJ(f).
\]
Taking the infimum proves \eqref{lprate}. No bound on slopes at the boundary enters this argument.
\end{proof}

\begin{remark}
The program can be large. For $T<0$, rational separation at $t=0$ supplies a maximum of rational affine forms $g$ with $(\nu^+-\mu^-)g<0$, hence $L(g)<0$. Indeed one may attach an affine form to each source atom and impose an upper bound for every form at each target atom, with the source sum exceeding the target sum by at least one after rescaling. If $\gamma=0$, convergence alone need not decide equality.
\end{remark}

\begin{proposition}[Direct sums and duality]\label{direct}
Each of semistability, polystability and uniform stability holds for a direct sum exactly when it holds for every positive-dimensional factor. The three properties and the two constants are invariant under matroid duality.
\end{proposition}
\begin{proof}
For $P=P_1\times P_2$ the lattice is a product. Put $A_i=S_i/V_i$ and $\alpha=A_1/(A_1+A_2)$. As signed measures,
\[
 L=\alpha L_1\otimes\mu_2+(1-\alpha)\mu_1\otimes L_2 .
\]
Testing one variable proves necessity. Integrating convex slices gives semistability. For a rational piecewise affine test, equality forces the continuous nonnegative slice gaps to vanish everywhere. Slices at rational parameters are affine under polystability of the factors, hence all slices are affine by continuity. A separately affine convex function on a product is affine, since its Hessian has zero diagonal blocks and is positive semidefinite in the interior. For the uniform assertion, the block diagonal tensor with blocks $\alpha H_1/V_2$ and $(1-\alpha)H_2/V_1$ satisfies (2) of Theorem~\ref{main}. Finally $P(M^*)=\one-P(M)$ is a lattice isometry.
\end{proof}

\section{The anticanonical case}\label{antican}

Let $M$ be connected on $n\ge2$ elements. In this section the difference lattice is $\Z^E\cap\{x(E)=0\}$. We use standard toric divisor theory \cite{CLS}, translating $P$ by any vertex when a polytope in the character space is required. Write $\mathcal L_P$ for the resulting ample line bundle. Our normal fan convention uses inward normals.

\subsection{Integrality from contraction and deletion}
Indecomposability of connected matroid polytopes underlies the Picard calculation \cite{Ngu,PP}. The local implication from $\Q$-Gorenstein to Gorenstein also follows from Hallam--Machacek \cite[Theorem 6.3]{HM}. Indeed a basis cone consists of weights satisfying $w_i\le w_j$ for all permissible exchanges $i\in B$, $j\notin B$, modulo constants. This is the braid cone of a length-one poset. We include a direct proof to extract the component counts, including for singleton sets that need not be flats. Compare \cite[Theorem 6.1 and Lemmas 6.2--6.5]{LM}.

\begin{lemma}\label{cartier}
$\operatorname{Pic}(X_M)=\Z[\mathcal L_P]$. If $K_{X_M}$ is $\Q$-Cartier, then there are a positive integer $h$ and an integral vector $v$ with $v(E)=hr$ for which
\begin{equation}\label{reflex}
 Q=hP-v
\end{equation}
is reflexive. Its primitive facet equations have constant term one, and
\begin{equation}\label{count}
 h-v_e=c(M/e),\qquad v_e=c(M\setminus e)
 \quad(e\in E).
\end{equation}
Conversely, such a reflexive translate of a dilation gives a Gorenstein Fano $X_M$.
\end{lemma}

\begin{proof}
A Cartier support function has a linear datum $m_B$ on the maximal cone at each basis $B$. Across an exchange $B\to B-i+j$ the difference of the data is an integral multiple of $e_j-e_i$. At $B$ the bipartite graph of these exchanges on $B\sqcup(E\setminus B)$ is connected. Indeed its root directions span the tangent space of dimension $n-1$, using the edge description in \cite{GGMS}. Two exchanges sharing an endpoint give three pairwise adjacent vertices including $B$. The differences around that triangle sum to zero, so their three multipliers coincide. Connectivity first at a vertex and then along the graph of the polytope makes the multiplier global. Thus $m_B=h\one_B-v$ for a common $h$ and $v$ with $v(E)=hr$. This proves the Picard assertion since translations are linear support functions. For rational data the same argument gives rational $h,v$.

Apply it to $-K_{X_M}$. Intersecting with $\mathcal L_P^{d-1}$ gives $h(\mathcal L_P^d)=\sum_\rho\deg_{\mathcal L_P}D_\rho>0$, the sum over invariant prime divisors. Thus $h>0$ and the divisor is ample. Its polytope is \eqref{reflex} with facet constants one. At this point integrality remains to be proved.

Fix $e$ and let $C_1,\ldots,C_k$ be the components of $M/e$, of ranks $r_i$. The restriction to $C_i\cup\{e\}$ is connected. Otherwise connectivity after contracting $e$ forces $e$ to be a coloop of that restriction. This would give $r_M(C_i)=r_i$ and $r_M(E\setminus C_i)=r-r_i$, contradicting connectivity of $M$. The restriction to $E\setminus C_i$ is connected as a union of such restrictions sharing $e$, or is the singleton $\{e\}$. The contraction by $E\setminus C_i$ is the connected matroid $(M/e)|C_i$. This reasoning includes a singleton loop of $M/e$.

The face maximizing $x(E\setminus C_i)$ is the product of these restriction and contraction polytopes. It has dimension $n-2$, so $x(C_i)\ge r_i$ is a facet, primitive since a root across $C_i$ pairs to one. In $Q$ its constant is $v(C_i)-hr_i=1$. Summation gives $h-v_e=k$. Applying this to $M^*$ with translating vector $h\one-v$ gives the other equality in \eqref{count}. Thus both $h,v$ are integral, making $Q$ a lattice polytope with polar a lattice polytope. The converse follows from the toric dictionary for a reflexive polytope.
\end{proof}

In particular one can test the hypothesis of Theorem~\ref{geo} by forming the counts \eqref{count}, checking that $h$ is constant and $v(E)=hr$, and checking each primitive facet constant of $hP-v$. A constant count alone is not used as a sufficient condition.

\subsection{The radial identity}
Write $p=v/h$. All primitive facet heights $\ell_F(p)$ equal $1/h$. The following is the rescaled radial calculation of \cite[Lemma 4.9]{BB} and \cite[Proposition 19 and Corollary 20]{Yao}. The divergence theorem, valid also for Lipschitz piecewise affine $f$, gives
\begin{equation}\label{radial}
 \frac1h\int_{\partial P}f\,d\sigma
 = d\int_P f\,dx+\int_P (x-p)\cdot\nabla f\,dx .
\end{equation}
Thus $S/V=hd$ and $\DF(f)=h\int_P(x-p)\cdot\nabla f\,dx$. For affine $f$ the right side is $hV(b-p)\cdot\nabla f$. If $b\ne p$ this gives a negative rational affine test. Clearing denominators gives a toric product test configuration with negative Donaldson--Futaki invariant, using $\mathrm{DF}=-F_1$ in the notation of \cite[Proposition 4.2.1]{Don}. If $b=p$, convexity gives $\DF(f)\ge hI(f)$, with equality for every test positively homogeneous of degree one about $p$ after subtracting its value there. For instance use the absolute value of a nonzero rational linear form on $x-p$. This proves both sharp constants.

The vector $hb-v$ thus records the obstruction detected by the Futaki character \cite{Futaki,DT}. For smooth toric Fano manifolds Wang and Zhu \cite[Corollary~1.3]{WZ} proved that vanishing of this character suffices for K\"ahler--Einstein existence. Our normal fan may be singular, so we use the toric criterion of Berman and Berndtsson \cite{BB}.

\begin{proof}[Completion of the proof of Theorem~\ref{geo}]
By Lemma~\ref{cartier}, $Q$ is the anticanonical polytope. Its barycenter is $hb-v$. Vanishing gives a torus-invariant weak K\"ahler--Einstein metric by \cite[Theorem 1.2]{BB}. Existence of a weak K\"ahler--Einstein metric implies K-polystability for all normal test configurations by \cite[Theorem 1.1]{Ber}. This forces vanishing by product configurations, equivalently \cite[Corollary 1.2]{Ber}. Together with \eqref{radial} and Theorem~\ref{main} this proves the equivalences.
\end{proof}

The role of automorphisms in Theorem~\ref{geo} is particularly simple. The acting torus has dimension $d>0$, and its one-parameter subgroups give affine tests up to constants. Adding an affine function leaves $I$ unchanged and, under balance, also leaves $\DF$ unchanged. Thus \eqref{uniform} measures coercivity modulo these product directions.

For comparison, Li, Tian and Wang proved existence for K-polystable admissible $\Q$-Fano varieties \cite{LTWa}. In the variational approach of Berman, Boucksom and Jonsson \cite{BBJ}, Li, Tian and Wang treated uniform K-stability for singular Fano varieties \cite{LTWu}, and Li \cite{LiG} treated $G$-uniform stability for a connected reductive group containing a maximal torus. For complex log Fano pairs the equivalence of reduced uniform K-stability, K-polystability and weak K\"ahler--Einstein existence follows from these developments and Liu--Xu--Zhuang \cite[Theorem~1.6 and Remark~1.7]{LXZ}. The radial identity gives the additional quantitative information here, namely the exact constant for the functional in \eqref{uniform}.

\begin{corollary}\label{productsharp}
For a direct sum of positive-dimensional factors satisfying Theorem~\ref{geo} with $b_i=p_i$ and indices $h_i$, the optimal constant in \eqref{uniform} is $\min_i h_i$.
\end{corollary}
\begin{proof}
By Fubini and \eqref{radial}, $\DF(f)=\sum_i h_i R_i$, where
$R_i=\int_P(x_i-b_i)\cdot\nabla_i f\,dx$. Each $R_i\ge0$ by the supporting-plane inequality followed by Jensen on the $i$th factor. The sum of the $R_i$ is at least $I(f)$ by the same inequality at $b$. A homogeneous test on a minimizing factor gives equality.
\end{proof}
\subsection{Recognizing the index by one more dilation}
To compare a Gorenstein polytope with a competing matroid we will need a converse to the elementary translation rule for interior lattice points. For a polytope $P$ write $N^\circ_P(k)=|\operatorname{relint}(kP)\cap\Z^E|$.

\begin{theorem}\label{onedilation}
Suppose $M$ is connected, $n\ge2$, $h$ is a positive integer and $v\in\operatorname{relint}(hP)\cap\Z^E$. Then
\[
 hP-v\ \text{is reflexive}\quad\Longleftrightarrow\quad
 N^\circ_P(h+1)=|\cB(M)|.
\]
\end{theorem}
\begin{proof}
For a positive integer $k$ consider the inner polytope
\[
 R_k=\{z:z(E)=kr,\ z(F)\le k r(F)-1
        \text{ for }\varnothing\ne F\subsetneq E\}.
\]
The singleton and cosingleton inequalities bound all coordinates. By connectedness every proper nonempty rank constraint is nonconstant on $P$, so $R_k\cap\Z^E$ is the set of interior lattice points of $kP$.

The integrality of $R_k$ is the crossing-submodular integrality principle \cite{Fujishige}. Here is a direct proof. At a vertex take the integer span of the tight indicator rows and $\one$. It is closed under pointwise products. For tight $F,G$ with nonempty intersection and proper union, the two constants $-1$ on each side cancel in submodularity. Thus both intersection and union are tight. If the intersection is empty the product is zero, and if the union is full the product is $\one_F+\one_G-\one$. The rows span over $\R$ at a vertex, so distinguish any two coordinates. Products of rows and their complements therefore isolate each singleton. All right hand sides are integral, hence so is the vertex.

We have $v+P\subseteq R_{h+1}$ since $h r(F)-v(F)\ge1$. If $hP-v$ is reflexive, equality of polytopes follows by using the facet inequalities, all of height one. Conversely if a facet indexed by $S$ has height at least two, take a relative interior point $x$ of this facet. All other proper nonempty rank constraints are strict there, since distinct such indicators cannot give positively proportional normals modulo $\one$. Thus $v+x$ is interior to $R_{h+1}$ and on the boundary of $v+P$. The strict inclusion produces an extra integral vertex of $R_{h+1}$ by integrality. The lattice points of $P$ are precisely its basis vectors, proving the assertion.
\end{proof}

The proof applies to any integral base polytope of an integer submodular function of dimension $n-1$, replacing $|\cB(M)|$ by $|P\cap\Z^E|$. Equivalently, write $\sum_{k\ge0}|kP\cap\Z^E|t^k=h^*(t)/(1-t)^{d+1}$ with numerator of degree $s$. At the codegree $h=d+1-s$, reciprocity \cite{BR} gives
\[
 N_P^\circ(h)=h^*_s,\qquad
 N_P^\circ(h+1)=(d+1)h_s^*+h^*_{s-1}.
\]
Consequently $h_s^*=1$ and $h^*_{s-1}=h^*_1$ suffice for the Gorenstein property, with missing coefficients zero. Indeed these equations give the unique interior point at level $h$ and the count in Theorem~\ref{onedilation}. Compare the criterion for bipartite edge rings in \cite{Hat}. The restriction on the polytope matters. The Petersen graph edge polytope has numerator coefficients $(1,5,15,25,5,1)$ \cite[Example 4.6]{HKM}, which satisfy these two conditions but fail palindromicity.

\subsection{An extremal characterization of the Fano case}
\begin{corollary}\label{saturation}
For a balanced rational polytope with lattice measures, $\gamma\le1/(d+1)$. Equality holds precisely when all primitive facet heights at $b$ coincide. In particular a connected matroid on at least two elements is balanced with $\gamma=1/(d+1)$ if and only if its normal-fan variety is $\Q$-Gorenstein and K-polystable.
\end{corollary}
\begin{proof}
Take the gauge $g=\max_F g_F$ with $g_F=1-\ell_F/\ell_F(b)$. Then $g(b)=0$, $g=1$ on the boundary and $\mu g=d/(d+1)$ by cone integration. If its quotient is optimal, vary one affine piece to $(1+t)g_F$. The perturbed maximum $g_t$ still vanishes at $b$, and
\[
 \frac{d}{d+1}\nu g_t-\mu g_t
\]
has a minimum at zero. The active piece is unique almost everywhere for both measures. The derivative of the maximum at zero is $g_F$ on the cone from $b$ over $F$, and zero elsewhere, up to null sets. Difference quotients are uniformly bounded. Hence
\[
 \frac{d}{d+1}\frac{\sigma_F(F)}{S}
   =\frac{\ell_F(b)\sigma_F(F)}{(d+1)V}.
\]
All heights equal $dV/S$. Conversely equal heights give the bound in the other direction by \eqref{radial} with $p=b$ and $1/h=dV/S$. For a connected matroid equal heights make $(P-b)/(dV/S)$ a rational anticanonical polytope with the original normal fan, so $K_{X_M}$ is $\Q$-Cartier. Theorem~\ref{geo} proves the last assertion.
\end{proof}
\section{Connected split matroids}\label{splitsection}

We use $\Delta(r,n)=\{x\in[0,1]^n:x(E)=r\}$. For $2\le r\le n-2$, the connected split condition gives the irredundant noncoordinate cuts
\begin{equation}\label{cuts}
 P=\Delta(r,n)\cap\bigcap_{A\in\cH}\{x(A)\le a_A\},\quad
 |A\cap B|\le a_A+a_B-r\quad(A\ne B).
\end{equation}
Here $a_A\in\Z$, $0<a_A<|A|$ and $0<r-a_A<n-|A|$. These are the split flacets and their ranks \cite[Proposition 14]{JS}, \cite[Theorems 6 and 11]{BKS}. Conversely such data with full relative dimension define a connected split matroid. Indeed the rank formula of \cite[Theorem 6]{BKS} is
\begin{equation}\label{splitrank}
 r(X)=\min\big\{|X|,r,\min_{A\in\cH}(a_A+|X\setminus A|)\big\}.
\end{equation}
Each resulting rank bound follows from the cuts and the cube bounds, so \eqref{base} gives equality of polytopes. The open caps $x(A)>a_A$ in the hypersimplex are disjoint since
$x(A)+x(B)\le r+|A\cap B|$. Under duality the cuts become $E\setminus A$ with ranks $n-|A|-r+a_A$.

Let $R(m_1,\ldots,m_j)$ be the rank-two matroid with the indicated parallel class sizes. A \emph{Pasch system} on six points consists of the four triples of edges incident to the respective vertices of $K_4$, identifying its six edges with the six points.

\begin{theorem}[Classification and one-level test]\label{split}
For a connected split matroid with $n\ge2$, $X_M$ is $\Q$-Gorenstein exactly in the following list, up to duality and relabeling.
\begin{enumerate}
\item A simplex, $M=\U_{1,n}$, of index $h=n$.
\item $h=2$, $n=2r$, $2\le r\le n-2$, with $|A|=2a_A-1$ for every cut in \eqref{cuts}.
\item One cut, with $n=2m$, $r=m\ge2$, $|A|=m$, $a_A=1$ and $h=m+1$.
\item $R(2,2,1)$ or $R(2,2,2)$, of index $h=3$.
\end{enumerate}
The K-polystable members are the simplices, $R(2,2,2)$ and its dual, and in case (2) precisely the systems with no cuts, two complementary cuts, or the Pasch system. Every remaining member fails K-semistability.

Within the list K-polystability is equivalent to
\begin{equation}\label{lattice}
 \frac{\sum_{z\in kP\cap\Z^E}z}{k\,|kP\cap\Z^E|}=\frac vh
\end{equation}
for some positive integer $k$, equivalently for every $k$. At $k=1$ this says that $\Pr(e\in B)=c(M\setminus e)/h$ for a uniformly random basis $B$.
\end{theorem}

\subsection{Proof of the list}
Rank one and corank one give simplices directly. Assume both are at least two. If $h=2$, the only possible interior lattice point of $2P$ is $\one$, because $0<x_e<1$ in $P^\circ$. This forces $n=2r$. The cut equations yield $2a_A-|A|=1$. Conversely the half-vector is then strict and every actual facet has the required height.

Let $h>2$. For each $e$, at least one of $M/e$ and $M\setminus e$ is connected by the deletion--contraction connectivity lemma \cite[Lemma 6.3]{LM}. Equivalently at least one of $x_e=1$ and $x_e=0$ is a facet by the face dimension formula. They cannot both be facets, by \eqref{count}. Thus $v_e=1$ if the upper facet is missing and $v_e=h-1$ if the lower one is missing.

We first deal with an element $e$ missing its upper facet and having no parallel partner. In the average of the bases containing $e$, all other coordinates lie strictly between zero and one. Indeed $M/e$ has no loops by hypothesis and no coloops because $M$ has none. This point lies on at least two cut facets, say $A,B$, as the face has codimension at least two. Equality in the chain
\[
 a_A+a_B=x(A)+x(B)=r+x(A\cap B)-x(E\setminus(A\cup B))
 \le r+|A\cap B|\le a_A+a_B
\]
forces $A\cup B=E$ and $A\cap B=\{e\}$. An empty intersection would contradict full dimension. Thus $a_A+a_B=r+1$. A third cut $F$ would give
\[
 |F|+\one_{\{e\in F\}}\le 2a_F-r+1\le a_F,
\]
which is impossible. Adding the two facet equations gives $v_e=h-2$, hence $h=3$.

Both cut ranks are at least two. A rank-one cut would make $e$ parallel to its other members. Thus no parallel pairs occur anywhere, since a dependent pair in \eqref{cuts} must violate a rank-one bound (by the split independence description \cite{BKS}). Every element different from $e$ has its upper facet by the preceding argument, and lacks its lower facet. In the dual the two cuts are disjoint. The argument just given shows that every element other than $e$ has a parallel partner in the dual. Both dual cuts must have rank one. Consequently $|A|-a_A=|B|-a_B=1$. Also $v(A)=1+2(|A|-1)=3a_A-1$, and similarly for $B$. This gives $a_A=a_B=2$, $r=3$, $n=5$, and the dual is $R(2,2,1)$. The dual exception is covered at the same time.

It remains that every element is in a nonsingleton parallel class or a nonsingleton series class. These classes are disjoint in a connected matroid on more than two elements. Indeed a parallel pair and a series pair cannot intersect in a singleton by circuit--cocircuit orthogonality, and a common pair separates the matroid. By \eqref{splitrank}, each parallel pair lies in a rank-one cut, and two distinct rank-one cuts are disjoint by compatibility. Hence a maximal nonsingleton parallel class $A$ is a rank-one cut. Dually, the complement of a series class $T$ is a rank-$(r-1)$ cut. If both types occur, compatibility would force $A\cap(E\setminus T)=\varnothing$ whenever the two cuts are distinct. Thus $A=E\setminus T$. No further cut can occur, since its compatibility with $A$ forces it to be disjoint from $A$ and to have rank $r-1$, while its size would have to exceed $r-1=|T|-1$. Here $|T|=r$ follows from the dual rank-one equation for $T$. Such a cut would therefore be $T$ itself, forcing $x(A)=1$ throughout $P$ and contradicting full relative dimension. The two class sizes equal $h-1$ by the height-one condition in the matroid and its dual. This is case (3).

If all classes are parallel, two rank-one cuts force $r=2$. There are $j\ge3$ classes, each of size $h-1$. Since $v=\one$, $j(h-1)=2h$, giving $j=h=3$. The all-series case is dual. Conversely in case (3) take $v=1$ on $A$ and $v=m$ off $A$, with the notation meaning a coordinatewise assignment. The effective facets are $x_i=0$ on $A$, $x_j=1$ off $A$ and the cut. In case (4) give the pairs coordinate weight one and the possible singleton weight two. For either matroid the facets are the three class upper bounds and the lower bounds on elements in pairs. Direct substitution gives primitive height one throughout. This completes the list.

\subsection{Proof of balance and of the lattice test}
In case (2) the deviation of the integral of $x$ on a deleted cap from its mass times $\one/2$ is
\begin{equation}\label{capvector}
 c_A\left(\one_A-\frac{|A|}{n}\one\right),\qquad c_A>0 .
\end{equation}
This follows by symmetry inside and outside $A$, and $x(A)>a_A>|A|/2$. The same assertion holds for sums of $z/k$ over lattice points in each strict cap, since a deleted vertex exists at every level. The coefficient depends only on the cut size and the level. Thus balance is exactly cancellation of the vectors \eqref{capvector}.

Compatibility gives $|A\triangle B|\ge n-2$. For three distinct sets the sum of pairwise Hamming distances is at most $2n$, since each coordinate contributes at most two. Hence for $n\ge8$ there are at most two cuts. Two positive multiples of centered indicators cancel only for complementary sets. For such a pair the map $x\mapsto\one-x$ interchanges the two caps and preserves the truncated polytope. For $n=4$ there are no cuts. For $n=6$ the cuts are triples with pairwise intersections of size at most one. Each point has degree at most two. The coefficients in \eqref{capvector} are common, so cancellation means regularity. Degree one gives two complementary triples. Degree two gives four triples, each two meeting in exactly one point by counting the six pairs. Labeling points by these pairs gives the Pasch system. The proof works for volume and every lattice level simultaneously.

In case (3) put $s=x(A)=\sum_{j\notin A}(1-x_j)$. For $0\le s\le1$ the fibers are products of two scaled $(m-1)$-simplices. Thus
\[
 \E_\mu s=\frac{2m-1}{2m}>\frac{m}{m+1}=\frac{v(A)}h .
\]
For lattice points of $kP$, $s=z(A)$ now ranges from $0$ to $k$ with weights $w_s^2$, where $w_s=\binom{s+m-1}{m-1}$. Under weights $w_s$ alone the mean is $km/(m+1)$ by symmetry of weak compositions into $m+1$ parts. Multiplying again by the strictly increasing $w_s$ strictly raises the mean.

In case (4) let $s_i$ be the three class masses. Volume projects to $\Delta(2,3)$ with density proportional to $\prod_i s_i^{m_i-1}$. Lattice counts over $\sum s_i=2k$, $0\le s_i\le k$, are proportional to $\prod_{i:m_i=2}(s_i+1)$. The target class masses are all $2/3$ after rescaling. If there is a singleton, exchanging it with a pair in these formulas strictly favors a larger mass on the pair. Strictness at every $k$ follows, for example, from the permutation of $(k,k,0)$. If all sizes agree, transitivity gives balance on each level and in volume. This also handles the simplices. Theorem~\ref{geo} now proves all assertions of Theorem~\ref{split}.\hfill$\square$
In this list stability is also equivalent to the lattice automorphisms preserving $Q$ having no common nonzero fixed vector in its linear span. Indeed in the complementary case $-\mathrm{Id}$ preserves $Q$. In each other stable case a transitive coordinate group fixes only constants, including the edge action of $S_4$ for the Pasch system. The converse follows by invariance of the barycenter.

\section{What the scalar invariants and the bases miss}\label{limits}

\subsection{Recovering the matroid up to a pair}
Use the strong valuation convention. An invariant valuation is a relabeling-invariant function respecting linear relations among indicators of matroid base polytopes. The Tutte polynomial $T_M$ is valuative \cite{FS}. Its expansion in $(x-1),(y-1)$ records the numbers of subsets of each size and rank, since
\[
 T_M(x,y)=\sum_{F\subseteq E}(x-1)^{r-r(F)}(y-1)^{|F|-r(F)}.
\]

\begin{theorem}[Classification of the fibers]\label{pairs}
Let $M$ be a connected split matroid on $n\ge2$ elements with $X_M$ $\Q$-Gorenstein. Write $r=r_M(E)$. For an arbitrary rank-$r$ matroid $N$ on $n$ elements the following are equivalent.
\begin{enumerate}
\item $T_N=T_M$ and $N^\circ_{P(N)}(3)=N^\circ_{P(M)}(3)$.
\item All isomorphism-invariant valuations agree on $N$ and $M$.
\item Either $N\simeq M$, or $M,N$ form the following pair up to relabeling. We have $n=2r$, $r\ge3$. Each member is presented by \eqref{cuts} with exactly two noncoordinate cuts, of ranks $a,b'\ge2$, $a+b'=r+1$, with $|A|=2a-1$, $|B|=2b'-1$. In one member $A,B$ are complementary and in the other $|A\cap B|=1$.
\end{enumerate}
Thus these fibers on isomorphism classes have size at most two. Every indicated pair occurs. Both normal-fan varieties are Gorenstein Fano. The complementary member gives a K-polystable variety and the other a K-unstable one.
\end{theorem}

\begin{proof}
For (2)$\Rightarrow$(1), Ehrhart counts at positive integers are valuations by pointwise summation, and the dimension is determined by the degree. Apply Ehrhart reciprocity at $-3$ \cite{BR}. The unsigned interior count alone need not be treated as a valuation in varying dimension.

Suppose (1) holds. The rank-size distribution gives the number of bases and detects loops and coloops, the latter by duality.

First dispose of cases (1), (3), (4) of Theorem~\ref{split}, dualizing both matroids if needed, using $T_{M^*}(x,y)=T_M(y,x)$. Rank one is immediate. In case (3) there is a rank-one set of size $m$ in $N$. Its single cut already leaves exactly the required number of bases, so the bases coincide with the one-cut presentation. In rank two the counts of rank-one subsets of size $j\ge1$ are $\sum_i\binom{m_i}{j}$. Descending in $j$ recovers the parallel class multiplicities, which determine the matroid.

It remains to handle case (2). For $M$ formula \eqref{splitrank} gives
\begin{equation}\label{slack}
 g_M(F)=2r_M(F)-|F|
 =\min\{|F|,n-|F|,\min_A(1+|F\triangle A|)\}.
\end{equation}
In particular $g_M(F)\ge1$ on every nonempty proper subset. This transfers to $N$ by the Tutte polynomial. It implies connectedness since $g_N(F)+g_N(E\setminus F)>0$, and puts $\one$ in the interior of $2P(N)$. Now
\[
 N^\circ_{P(N)}(3)=N^\circ_{P(M)}(3)=|\cB(M)|=|\cB(N)|.
\]
Theorem~\ref{onedilation} shows that $2P(N)-\one$ is reflexive. Hence every noncoordinate facet of $N$ has $g_N(F)=1$.

Call a set with $g=1$ and $1<|F|<n-1$ distinguished. For $M$ these are precisely the cuts by \eqref{slack}. Their size multiset transfers to $N$. The bases of $N$ are exactly the $r$-sets violating none of its distinguished bounds, since these include every noncoordinate facet. A bound excludes a number of $r$-sets depending only on its size and rank. For $M$ the excluded families are disjoint, and the total number excluded for $N$ is the same. Thus no $r$-set violates two distinguished bounds of $N$. In particular they cannot be nested. For $F\subsetneq G$, one could choose $r_N(F)+1$ elements in $F$, extend inside $G$ to $r_N(G)+1$ and then to $r$ elements.

For $n\ge8$ there are at most two distinguished sets by the distance argument in Section~\ref{splitsection} for $M$. With fewer than two, reconstruction is complete. With two, write $a,b'$ for their ranks, $i=|A\cap B|$ and $o=|E\setminus(A\cup B)|$. For $M$, compatibility gives $i+o\le2$, and $i-o=2(a+b'-r-1)$ depends only on the sizes. For $N$, if $i,o>0$, submodularity forces $g_N(A\cap B)=g_N(A\cup B)=1$. Neither of these sets is $A$ or $B$, so they must be a singleton and a cosingleton. Thus $i=o=1$. If either is zero, the fixed difference already gives $i+o\le2$. The only choice left is $(i,o)=(0,0)$ or $(1,1)$ when the sizes sum to $n$. In this case $a+b'=r+1$. The overlap determines the isomorphism type, because it fixes the sizes of all four regions of the two-set diagram.

For $n=4$ there are no cuts. For $n=6$ all distinguished sets are triples. They intersect pairwise in at most one point, since two triples meeting in two points would force $g_N$ of their intersection to be one by submodularity, impossible for a pair. Thus each point has degree at most two. Three triples have union of size at least $9-3=6$, so each pair meets once with no common point, a unique configuration up to relabeling. Four form the Pasch system, and more are impossible. Two give exactly the stated ambiguity. This proves (1)$\Rightarrow$(3).

Finally take any displayed pair. Both systems satisfy \eqref{cuts} and the half-vector is strictly feasible. Write $\Delta=\Delta(r,2r)$. For $C=A,B$ let $D_C,F_C$ be the parts of $\Delta$ with $x(C)\ge a_C$ and $x(C)=a_C$, respectively. The former imposes one rank bound on the complement and the latter is a product of hypersimplices. They are matroid polytopes. Disjointness of the strict caps gives
\[
 \one_P=\one_\Delta-\sum_{C=A,B}(\one_{D_C}-\one_{F_C}).
\]
Up to relabeling every term on the right is independent of the overlap. This proves (3)$\Rightarrow$(2), the two-cut case of \cite[Theorem 5.3]{FS}. More generally the Tutte polynomial is universal on elementary split matroids \cite[Theorem B]{Universal}. The stability assertions follow from Theorem~\ref{split}. Choosing $a=2$ gives a pair in every rank at least three.
\end{proof}

The two varieties have identical anticanonical Hilbert functions by \eqref{reflex}. The magnitude of the obstruction is also explicit. For the overlapping member let $i$ be the shared element and $o$ the omitted element. The two coefficients in \eqref{capvector} are equal to a common $c_*>0$ since $x\mapsto\one-x$ sends one cap to a cap of the other type after relabeling. Thus the barycenter of $Q=2P-\one$ is $-(2c_*/V)(e_i-e_o)$. Its largest primitive facet height is $1+2c_*/V$, attained on the cuts, whose slacks are $1-y(A)$ and $1-y(B)$ in $Q$. Coordinate slacks cannot exceed this value. The toric formula \cite[Corollary 7.16]{BJ} therefore gives
\[
 \delta(X_M)=\frac{1}{1+2c_*/V}
\]
for this member and $\delta=1$ for the complementary one.

\begin{example}\label{six}
In the opening example $V_\Delta=66/120$ by inclusion--exclusion. On the cap for a triple $A$, the variables $1-x_i$ on $A$ and $x_j$ outside $A$ each sum to $t<1$. The product of the two simplex volumes is $t^4/4$. The cap has volume $1/20$, mean $t=5/6$, and the difference between an inside and an outside mean coordinate is $4/9$. Hence $V_P=9/20$. For $A=123,B=145$,
\[
 b=\tfrac12\one-\tfrac4{81}(e_1-e_6),\qquad
 \frac{\DF(x_1-x_6)}{2V_P}=-\frac8{81}.
\]
Thus $\delta=81/89$. For $123,456$ the two displacement vectors cancel. The vector moment is permutation equivariant, so its behavior is consistent with Theorem~\ref{pairs}.
\end{example}
\subsection{Why the third dilation is useful}
The Tutte polynomial alone does not suffice for an unrestricted competitor. In rank four on eight elements use $123$ of rank two and $45678$ of rank three as complementary cuts. A third matroid with the same Tutte polynomial is obtained as follows. Start with all four-sets satisfying
\[
 |B\cap123|\le2,\qquad |B\cap12345|\le3,
\]
and delete the two bases $1467,2568$. For the nested bounds, exchange from $B$ toward $C$ after removing $i\in B\setminus C$ is possible by choosing $j\in C\setminus B$ outside the largest of the nested sets tight at $B$ and not containing $i$ (or outside the empty set if there is none). Such $j$ exists by comparison of cardinalities there. If this exchange lands on a deleted basis, choose any other $j'\in C\setminus B$. One exists since $C$ was retained. All single exchanges from a deleted basis satisfy the nested bounds, and the two deleted bases are not adjacent. This proves exchange after deletion.

In both matroids the only sets of rank smaller than $\min(4,|F|)$ are one triple of rank two, ten four-sets of rank three and one five-set of rank three. Indeed the nested bounds exclude $5+5-2=8$ four-sets before deletion. Every five-set other than $12345$ contains an allowed four-set after deletion. With one outside element there are at least three choices containing it, and with two or more one can fix two outside elements and complete in at least three ways. Every triple except $123$ extends, since at most two deletions occur and at least three fourth elements were possible. Every pair extends to such a triple, and every set of size at least six contains a five-set of full rank. The complementary counts follow from \eqref{splitrank}. The full rank-size tables therefore agree. Yet the nested example has $62$ interior points in $3P$, against $60$ in the pair. To see this, an interior point must be $\one+\one_B$ with $|B|=4$. The only nontrivial $g=1$ sets are $123,12345$, imposing the nested bounds. The two deleted four-sets themselves have $g=2$ and give the extra points.
\subsection{A Gorenstein counterexample beyond the split class}
The next example concerns the first level of the \emph{original} polytope $P$. For $Q=hP-v$ the normalized lattice mean at level $k$ is $h$ times that of $P$ at level $hk$, minus $v$. In the example no anticanonical level has zero mean. For the question concerning anticanonical levels see \cite[\S1.1]{JRZ}.

\begin{proposition}\label{k4}
There exists a connected matroid of rank five on ten elements for which $2P-\one$ is reflexive and every element belongs to exactly half the bases, but \eqref{lattice} fails at every level $k\ge2$ and $X_M$ is K-unstable.
\end{proposition}

\begin{proof}
In the cycle matroid of $K_4$ mark $e=12$ and $f=13$, and put $g=23$, $j=14$. Form a matroid $2$-sum with a separate copy of $\U_{2,4}$ at each marked edge \cite{Oxl}. Denote the three new coordinates at each edge by $y$ and $z$. In the base polytope of $K_4$ substitute
\[
 x_e=y_1+y_2+y_3-1,\qquad x_f=z_1+z_2+z_3-1,
\]
and impose the unit cube bounds on the new coordinates. This gives exactly $P$. Indeed, decompose the projected vector into spanning trees, then, conditional on each marked bit $a$, choose a subset of size $1+a$ on its three replacements. One can realize the prescribed marginals because the slice of the unit cube with sum $1+t$ is
$(1-t)\Delta(1,3)+t\Delta(2,3)$ for $0\le t\le1$. To verify this identity, its vertices have coordinates $1,t,0$ up to permutation and each is a corresponding convex combination. The resulting joint distribution is supported on the bases of the two sums by the basis rule for $2$-sums.

The $K_4$ polytope is $\Delta(3,6)$ with the four triangle cuts of rank two. The new half-vector is strictly feasible in the dimension-nine affine space of total sum five. This proves connectivity. Every defining inequality has primitive height one after dilation by two and translation by $\one$, as is seen by substitution in the coordinate and triangle inequalities. Each tree has precisely nine expansions. Each marked edge occurs in half of all trees by symmetry, hence each new coordinate has mean $(1+1/2)/3=1/2$ as well.

For the quantitative obstruction set $D(k)=\sum_{x\in kP\cap\Z^{10}}(x_g-x_j)$. A marked coordinate of value $t$ has
\[
 w_k(t)=\binom{k+t+2}{2}-3\binom{t+1}{2}
       =\binom{k+2}{2}+t(k-t)
\]
lattice lifts. This weight is unchanged by $t\mapsto k-t$. The weighted sum of $x_g-x_j$ on $k\Delta(3,6)$ is zero by exchange of $g,j$. For a deleted triangle write $u$ for the three deficits from $k$ on that triangle and $v'$ for the other coordinates, both with sum $s<k$. In triangles $123,234$ the two marked edges are on the same side, and in $124,134$ they are on opposite sides. Relabeling coordinates in each triple gives, with $C_s=\{u\in\Z_{\ge0}^3:\sum u_i=s\}$,
\begin{equation}\label{dsum}
 D(k)=2\sum_{s=0}^{k-1}\ \sum_{u,v'\in C_s}
 (k-u_3-v'_3)w_k(u_1)\big(w_k(v'_1)-w_k(u_2)\big).
\end{equation}
This is a polynomial of degree at most ten. For any coordinate $i$, its lattice sum is the Ehrhart polynomial of the integral lift $\{(x,t):x\in P,\ 0\le t\le x_i\}$ minus that of $P$. The lift is integral since it is the convex hull of the two graphs on the vertices. Ordinary Ehrhart theory \cite{BR} also identifies the leading coefficient of the difference with the integral of that coordinate.

For reproducibility the eleven values from \eqref{dsum}, starting at zero, are
\[
 0,\ 0,\ 4,\ 80,\ 752,\ 4624,\ 21420,\ 80832,\ 260964,\ 745008,\ 1925352 .
\]
Substitution at these eleven integers proves the polynomial identity
\[
 D(k)=\frac{k(k-1)(k+1)^2(k+2)(k+3)}{151200}
       (11k^4+44k^3+151k^2+214k+120).
\]
In particular $\int_P(x_g-x_j)\,dx=11/151200>0$. Theorem~\ref{geo} and the negative affine test $x_j-x_g$ finish the proof.
\end{proof}

\subsection{Why a fixed list of lattice levels cannot suffice for log pairs}
Here we change the boundary measure explicitly. If $p\in P^\circ$ is rational and $0<\lambda\in\Q$ is small enough that $\lambda\ell_F(p)\le1$ for every facet, set
\begin{equation}\label{logpair}
 D_p=\sum_F(1-\lambda\ell_F(p))D_F .
\end{equation}
The corresponding toric log Fano pair has anticanonical polytope $\lambda(P-p)$, since its coefficients for $-(K_{X_M}+D_p)$ are $\lambda\ell_F(p)>0$. The usual toric discrepancy criterion gives klt, and the normal fan gives ampleness \cite{CLS,BB}. The relevant boundary weights are now proportional to $\ell_F(p)$. By \cite[Theorem 1.2]{BB} and \cite[Theorem 4.8]{Ber}, log K-polystability is equivalent to $b=p$. If $b\ne p$ a product configuration of one sign has negative invariant. We use the same rational $\lambda$ for both members of each pair below.

\begin{theorem}\label{logpairs}
For any finite set $T$ of positive integers there are two connected rank-three paving matroids on the same number $n$ of elements with identical isomorphism-invariant valuations and with $p=(3/n)\one$ in both interiors. For all $k\in T$ the lattice points in the original dilates $kP$ have mean $kp$ in both examples. These levels concern the original polarization, independently of the Cartier index of the log pair. For the pairs \eqref{logpair}, one is K-polystable and the other K-unstable.
\end{theorem}

\begin{proof}
In rank three use blocks $A$ of sizes $s\ge3$ meeting pairwise in at most one point, with cuts $x(A)\le2$. All sizes below are bounded independently of $n$. The presentation \eqref{cuts} applies for large $n$, and $p$ is strictly feasible. The resulting matroid is paving since every pair is independent.

For a strict cap of size $s$, fix $i\in A$, $j\notin A$. Put $q=n-s$ and write $A_s(k,n)$ for the sum of $x_i-x_j$ on the lattice points of the cap at scale $k$. With $u=x(E\setminus A)<k$ and $N_{s,k}(v)=[z^v](1+z+\dots+z^k)^s$, symmetry gives
\begin{equation}\label{As}
 A_s(k,n)=\sum_{u=0}^{k-1}N_{s,k}(3k-u)
 \left(\frac{3k-u}{s}\binom{q+u-1}{u}
        -\binom{q+u-1}{u-1}\right).
\end{equation}
The last binomial is zero at $u=0$. The formula is a polynomial in $n$ of degree at most $k-1$ for fixed $s,k$.

In contrast, let $W_s(n)=n!\int_{\rm cap}(x_i-x_j)\,dx$. The slice $x(E\setminus A)=u\in[0,1]$ has volume density $u^{q-1}g_s(u)/(q-1)!$, where
\[
 g_s(u)=\frac1{(s-1)!}\sum_{l=0}^{2}(-1)^l\binom{s}{l}(3-l-u)^{s-1}
       =\sum_{j'=0}^{s-1} b_{j'}u^{j'} .
\]
This is inclusion--exclusion on the cube slice of sum $3-u$. Eliminating one coordinate in each block shows the slice formula uses lattice volume with no additional factor. Integration gives
\begin{equation}\label{Ws}
 W_s(n)=\prod_{l=0}^s(n-l)\sum_{j'=0}^{s-1} b_{j'}
 \left(\frac{3}{s(q+j')}-\frac{n}{sq(q+j'+1)}\right).
\end{equation}
The displayed denominators in $n$ cancel against the product. The result has degree exactly $s$ with leading coefficient $2g_s(1)/s>0$.

Choose $1+\sum_{k\in T}k$ consecutive sizes beginning with three. By rational linear algebra there are fixed integers $X_s$, not all zero, such that
\[
 \sum_s s X_s A_s(k,n)\equiv0\quad(k\in T).
\]
Indeed the coefficients give at most $\sum_{k\in T}k$ equations. By distinct degrees $\sum_s s X_s W_s(n)$ is a nonzero polynomial.

Take $n=2p_0$ with $p_0$ a sufficiently large prime. On each half identify the points with $\Z/p_0\Z$ and use full translation orbits of blocks. Any fixed finite number of orbits of the prescribed sizes can be chosen with all intersections at most one. To see this, for a nonzero shift $t$, an $s$-set meeting its translate in at least two points has at most $s-2$ runs around the cycle of step $t$. Choosing start points and run lengths excludes $O_s(p_0^{s-2})$ sets for this shift. Over all shifts this is $O_s(p_0^{s-1})$. Each already chosen block rules out $O_s(p_0^{s-2})$ candidates by intersection in two points, and there are $O(p_0)$ such blocks. The supply is of order $p_0^s$. Translation invariance of the previous choices makes the entire new orbit admissible.

For the first matroid take $|X_s|$ orbits of size-$s$ blocks on each half. For the second take $2\max(X_s,0)$ on the first half and $2\max(-X_s,0)$ on the second. The two size histograms agree, so the indicator argument of Theorem~\ref{pairs} applies. Each orbit contributes degree $s$ at every point in its half. By symmetry, the centered cap sum is $A_s(k,n)(\one_A-(s/n)\one)$, and the volume analogue has coefficient $W_s(n)/n!$. Thus the first polytope has normalized lattice means $p$ at all levels and volume barycenter $p$. For the second, if $i$ is in the first half and $j$ in the second, the sum of $x_i-x_j$ on $kP\cap\Z^E$ is $-2\sum_s s X_s A_s(k,n)$, zero at the given levels. Its integral on $P$ is $-2\sum_s s X_s W_s(n)/n!$, nonzero for all sufficiently large $p_0$. The log barycenter criterion proves the claim.
\end{proof}

\subsection{An affine obstruction without a representation}
Return to the unweighted functional \eqref{func}. We illustrate it on a family containing the V\'amos matroid. Even when the upper and lower coordinate facets have a common height, the additional cuts can change the affine obstruction.

\begin{proposition}\label{vamos}
Consider a rank-$r$ sparse paving matroid on $2r$ elements, $r\ge3$, with circuit-hyperplanes $\mathcal H$. Then the two barycenters $\barx(\mu)$ and $\barx(\nu)$ agree exactly when the hypergraph $\mathcal H$ is regular. Otherwise there is a negative affine test. In particular the V\'amos matroid is torically K-unstable.
\end{proposition}
\begin{proof}
The defining noncoordinate cuts are $x(A)\le r-1$ for $A\in\mathcal H$, with $|A|=r$ and $|A\cap B|\le r-2$ for distinct blocks \cite{JS}. The point $p=\one/2$ is strictly feasible. Set
\[
 z=\sum_{A\in\mathcal H}(\one_A-p),\quad
 W=\frac{1}{((r-1)!)^2},\quad
 B(f)=\sum_{A\in\mathcal H}\int_{x(A)=r-1,\ x\in P} f\,d\sigma .
\]
On a deleted cap the deficits on $A$ and the coordinates off $A$ each sum to $t<1$. The volume density is $Wt^{2r-2}$, and the difference between the inside and outside mean coordinates is $1-2t/r$. The entire section at $t=1$ survives by compatibility and has lattice area $W$. Therefore
\[
 \int_P(x-p)\,dx=-\frac{W}{2r-1}\frac{(r-1)^2}{r^2}\,z,\qquad
 B(x-p)=W(1-2/r)z.
\]
The coordinate heights at $p$ are $1/2$ and the cut heights are $(r-2)/2$. Applying divergence to $(x-p)f$ and to $x-p$ gives
\[
 \DF(f)=2\int_P (x-p)\cdot\nabla f\,dx
       -(r-3)\big[B(f)-B(1)\mu f\big].
\]
If $z=0$, both moments vanish, hence so does $\DF$ on affine functions. Otherwise $f=z\cdot(x-p)$ makes the first term strictly negative and the second nonpositive. This proves the criterion because $z=0$ is precisely regularity.

For the V\'amos example partition the eight points into pairs $A,B,C,D$. Take all unions of two pairs except $C\cup D$ as the five circuit-hyperplanes \cite{Oxl}. The degrees on $A,B$ are three and those on $C,D$ are two. In this case $\|z\|^2=2$, $V=193/420$ by cube inclusion--exclusion and cap subtraction, and $\int_P f\,dx=-1/224$. The formula gives $\DF(f)=-14807/389088$.

For completeness, if the four pairs spanned two-dimensional spaces in a representation, the spaces for $A,B$ would meet in a line. The intersections of the space for $C$ with these two spaces must be that same line. Otherwise they span $C$ inside $A+B$, contradicting the rank four of $A\cup B\cup C$. The same holds for $D$, contrary to the independence of $C\cup D$. This proves nonrepresentability over every field.
\end{proof}

\section{The sharp test on a hypersimplex}\label{hyp}

Let $P=\Delta(r,n)$, $2\le r\le n-2$. Its two families of facets $x_i=0$ and $x_i=1$ have respective lattice boundary integrals $B_0(f),B_1(f)$. Put
\[
 D_j(f)=B_j(f)-B_j(1)\mu f,\qquad
 \DF_{\alpha,\beta}=\alpha D_0+\beta D_1\quad(\alpha,\beta>0).
\]
Both families have barycenter $b=(r/n)\one$ by coordinate symmetry. Write $\kappa_{\alpha,\beta}$ for the infimum of $\DF_{\alpha,\beta}/I$ over nonaffine tests, so that $\kappa_{1,1}=\kappa$. We determine it in all three regimes. The positive reduced quotient differs from the $L^2$ problem for destabilizing tests studied in \cite{Sze}.

Put $c=r/n$, $A=1-c$, $b=c\one$, $a(x)=\max_i x_i-c$. Let
\[
 U(t)=\vol\{x\in P:a(x)\le t\},\qquad
 w(t)=U'(t),\qquad H_*=\int_0^A t w(t)\,dt .
\]
Use the left limit for $w(A)$. By inclusion--exclusion on a simplex (compare the largest spacing distribution in \cite{Holst}),
\begin{equation}\label{truncated}
 U(t)=\frac1{(n-1)!}\sum_{j=0}^n(-1)^j\binom nj
           \big(r-j(c+t)\big)_+^{n-1},\qquad 0\le t\le A .
\end{equation}
In particular $U(A)=V$, $H_*=AV-\int_0^A U(t)\,dt$ and $w(A)$ is the total lattice area of the upper facets. The last assertion follows by differentiating the common upper bound, since each coordinate normal is primitive.

\begin{theorem}[Sharp constant and extremizing rays]\label{sharp}
Set $\Delta_0=\alpha A-\beta c$. If $\Delta_0>0$, then
\begin{equation}\label{ksharp}
 \frac{\beta}{A}<\kappa_{\alpha,\beta}=
 \frac{\alpha}{c}-\frac{\Delta_0}{c}\,w(A)
       \left(\frac{A}{H_*}-\frac1V\right)<\frac{\alpha}{c}.
\end{equation}
All nonaffine continuous convex equality cases are $\lambda\max_i x_i+\ell(x)$ with $\lambda>0$ and $\ell$ affine. If $\Delta_0<0$, replace $(r,\alpha,\beta)$ by $(n-r,\beta,\alpha)$ in the formula and use $-\min_i x_i$ as generator. If $\Delta_0=0$, then $\kappa_{\alpha,\beta}=\alpha/c=\beta/A$. Equality holds exactly for functions affine along every ray from $b$.
\end{theorem}

In particular, for lattice measures the generator is the largest coordinate when $2\le r<n/2$. At $2r=n$ the constant is $2$. Rank one and corank one lie outside the two-family convention and give the simplex constant $n$ by Theorem~\ref{geo}.

\subsection{Two facts about a uniform simplex}
For a probability vector $y$ with $m$ coordinates, let $\mathcal S_m(u)$ denote the uniform law on the simplex truncated by $\max y_i\le u$, $1/m<u\le1$. A vector majorizes another if the partial sums of its decreasing rearrangement dominate the corresponding sums of the other vector, with equal totals. A symmetric convex function is nondecreasing under majorization, by convexity on the hull of permutations \cite[Propositions 3.C.2 and 4.C.1]{MOA}. Conditional laws at fixed maxima below use the uniform slice with one specified maximizing coordinate, averaged over the possible coordinates. We take continuous limits at the endpoints.

\begin{lemma}\label{major}
For a continuous symmetric convex function $\Phi$ on the simplex, its mean under $\mathcal S_m(u)$ is nondecreasing in $u$. Its conditional mean at fixed maximum $v$ is also nondecreasing in $v$.
\end{lemma}
\begin{proof}
For two coordinates this follows from symmetry and convexity. For the induction, put a maximizing coordinate first. The others divided by $1-v$ have law $\mathcal S_{m-1}(\min(1,v/(1-v)))$ by slicing. The function
$\Phi(v,(1-v)y)$ is symmetric convex in $y$. When increasing $v$ first keep the old law of $y$. The vector becomes larger in majorization order because the sum of the $j$ largest entries is
\[
 v+(1-v)\sum_{i=1}^{j-1}y_{[i]},\qquad 1\le j\le m.
\]
The first coordinate stays largest. Changing next to the new law can only raise the mean by induction. Truncation at $u$ just conditions this monotone conditional mean on $v\le u$. This proves both assertions.
\end{proof}

\begin{lemma}\label{logconc}
On $0<t<A$ the function $s\mapsto\log w(e^s)$, with $t=e^s$, is concave. Consequently, writing $T(t)=\int_0^t u w(u)\,du$,
\begin{equation}\label{ratio}
 \frac{T(t)}{t^2 w(t)}\ \le\ \frac{H_*}{A^2w(A)} .
\end{equation}
\end{lemma}
\begin{proof}
Let $W_m(z)$ be the probability on the full uniform simplex that $\max y_i\le 1/m+z$, continued by one for $z\ge b_m=(m-1)/m$. We prove by induction that both $W_m(e^s)$ and its density in the original variable $W'_m(e^s)$ are log-concave on their positive ranges. For $m=2$, $W_2(z)=\min(2z,1)$, with density $2$ on $(0,1/2)$ and zero above $1/2$ (choose the left value at the endpoint). Slicing according to the largest coordinate as before gives
\[
 W'_m(z)=m(m-1)(b_m-z)^{m-2}W_{m-1}
 \left(\frac{mz}{(m-1)(b_m-z)}\right),\quad 0<z<b_m .
\]
Indeed an individual coordinate has density $(m-1)(1-y)^{m-2}$. The ratio $W_{m-1}(u)/u^{m-2}$ is nonincreasing since scaling an enlarged truncated simplex about its center into the smaller one preserves nonnegativity. Hence
$K(s)=\log W_{m-1}(e^s)-(m-2)s$ is concave and nonincreasing. Up to a constant,
\[
 \log W'_m(e^s)=(m-2)s+
 K\left(\log\frac m{m-1}+s-\log(b_m-e^s)\right).
\]
The inner function is convex, so the expression is concave. Integrating the log-concave density $p(s)=e^s W'_m(e^s)$ from $-\infty$ to $s$ preserves log-concavity. Indeed $\big(\int_{-\infty}^s p(v)\,dv\big)/p(s)=\int_0^\infty p(s-u)/p(s)\,du$ is nondecreasing wherever $p>0$, and the cumulative function is constant beyond the support.

For $t\le A$, $U(t)$ is a fixed positive multiple of $W_n(t/r)$ by the scaling $x=ry$. Here $A/r<b_n$ because $r>1$, so $w(A)>0$. Finally,
$T(t)/(t^2w(t))=\int_0^1 u\,w(ut)/w(t)\,du$ is nondecreasing by the same ratio argument. This proves \eqref{ratio}.
\end{proof}

\subsection{Proof of the sharp inequality}
By $x\mapsto\one-x$ it suffices to take $\Delta_0\ge0$. Average over coordinate permutations and subtract the value at $b$. This preserves $\DF_{\alpha,\beta}$ and $I$, and the symmetric average has minimum zero at $b$. First take $f$ smooth, convex and symmetric on the entire affine hyperplane $x(E)=r$, with this normalization. These functions are dense in the normalized symmetric class by the affine approximation in Section~\ref{analytic}, followed by smoothing and averaging. Write $F=\int_P f\,dx=I(f)$ and put
\[
 m(t)=\E[f(x)\mid a=t],\qquad
 R(t)=\E[(x-b)\cdot\nabla f(x)-f(x)\mid a=t]\ge0.
\]
The upper endpoint law equals the normalized upper facet measure. Indeed slicing at $x_i=c+t$ uses lattice area, and the tie sets have zero slice measure for $0<t\le A$. Lemma~\ref{major} applied to $f(ry)$ on the full simplex and truncated at $\max y_i\le1/r$ gives $D_1(f)\ge0$. Applied after $x\mapsto\one-x$ it gives $D_0(f)\ge0$. Put $\mathcal R=\int_0^A R(t)w(t)\,dt$. The divergence theorem gives
\begin{align}
 cD_0(f)+AD_1(f)&=F+\mathcal R,\label{twoorbit}\\
 c\DF_{\alpha,\beta}(f)&=\alpha(F+\mathcal R)
       -\Delta_0 w(A)\left(m(A)-F/V\right).\label{twoorbit2}
\end{align}
Indeed $cB_0(1)+AB_1(1)=dV$. The main step is to bound the endpoint excess in the second identity by a multiple of $F$ plus an absorbable fraction of $\mathcal R$.

Conditional on $a=t$ and on the first coordinate attaining the maximum, write $x=b+t z$. Then $z_1=1$ and the variables $y_i=(1-z_i)/n$, $2\le i\le n$, form a probability vector with law
\[
 \mathcal S_{n-1}\left(\min\left(1,\frac{1+c/t}{n}\right)\right).
\]
This follows from $\sum z_i=0$ and $-c/t\le z_i\le1$. The truncation bound decreases as $t$ increases. The function of $y$ obtained from $f(b+(t+h)z)$ is symmetric convex. Lemma~\ref{major} thus bounds $m(t+h)$ above by its expectation with the old law at $t$. Differentiating from the right gives almost everywhere
\begin{equation}\label{sliced}
 t m'(t)\le m(t)+R(t).
\end{equation}
The means are locally Lipschitz up to $A$ away from zero. Indeed the truncation parameter is locally Lipschitz, the symmetric difference of two truncations lies in a union of coordinate strips of width equal to the parameter change, and the smallest bound $1/(n-r)$ exceeds $1/(n-1)$. Global smooth extension of $f$ justifies evaluation at the old slice.

Integrate \eqref{sliced} for $m(t)/t$ from $t$ to $A$, multiply by $t w(t)$ and integrate again. By \eqref{ratio},
\begin{equation}\label{endineq}
 m(A)-\frac{AF}{H_*}
 \le \frac{A}{H_*}\int_0^A \frac{R(t)T(t)}{t^2}\,dt
 \le \frac1{Aw(A)}\int_0^A R(t)w(t)\,dt .
\end{equation}
Write $K$ for the middle expression in \eqref{ksharp}, including the case $\Delta_0=0$. Substitution into \eqref{twoorbit2} gives
\begin{equation}\label{strongsharp}
 \DF_{\alpha,\beta}(f)\ge K I(f)+\frac{\beta}{A}\mathcal R(f),
\end{equation}
since $(\alpha-\Delta_0/A)/c=\beta/A$. For any continuous $f$ set $g=f-f(b)$. The remainder extends by
\begin{align}
 \mathcal R(f)&=cB_0(g)+A B_1(g)-(d+1)\int_Pg\,dx\notag\\
 &=(d+1)\sum_{F'}\ell_{F'}(b)\int_{F'}\int_0^1 s^{d-1}
 \big[s g(y)-g(b+s(y-b))\big]\,ds\,d\sigma_{F'}(y).\label{coneslack}
\end{align}
The second line is cone integration. This functional is continuous in the uniform norm and permutation invariant. Hence \eqref{strongsharp} holds before symmetrization and for all continuous convex functions. On this class the integrand is nonnegative. Vanishing is equivalent to affinity on every ray, by continuity. For $\Delta_0=0$, \eqref{twoorbit2} is exact without an endpoint term, proving that case.

For the rational test $a(x)$, $\mathcal R=0$ and $m(t)=t$, so \eqref{strongsharp} is sharp. Also $D_1(a)>0$ since $H_*<AV$. To see $D_0(a)>0$, apply Lemma~\ref{major} to the globally defined symmetric convex function $y\mapsto a(\one-(n-r)y)$. Its conditional mean starts at zero, tends at the truncation endpoint $1/(n-r)$ to a positive value and is nondecreasing. The endpoint value is positive because almost every point of a lower facet differs from $b$ and $a$ vanishes only at $b$. The maximum has positive density on the intervening open interval. Thus the endpoint strictly exceeds the full truncated mean. Equation \eqref{twoorbit} makes the quotient of $a$ a strict weighted average of $\alpha/c$ and $\beta/A$ if $\Delta_0>0$.

\subsection{Rigidity}
Suppose $\Delta_0>0$ and equality holds in the optimal quotient. By \eqref{strongsharp} and \eqref{coneslack}, the function is affine along every ray from $b$. Let $g$ now be its permutation average minus its value at $b$. This is homogeneous of degree one about $b$ and nonnegative. Set $F=\int_P g\,dx$ and let $m$ refer to $g$. Equation \eqref{twoorbit2}, extended by continuity, forces $m(A)=AF/H_*$ because $\Delta_0>0$.

Homogeneity and Lemma~\ref{major} make $m(t)/t$ nonincreasing. Indeed fix $0<t_0<\min(A,c/(n-1))$, so $\Phi(y)=g(b+t_0 z(y))/t_0$ is defined on the full simplex of the slice construction. Its mean on the indicated truncated simplex equals $m(t)/t$. The endpoint equality says its weighted average with weight $tw(t)$ equals its minimum, making the mean constant for every truncation bound in $[1/(n-r),1]$. For bounds tending to one from below, the mean on the removed part is therefore also the full mean. The removed part shrinks to the vertices, where $\Phi$ has a common value by symmetry. A convex function on the simplex is bounded above by this vertex value, so continuity forces constancy. Thus $g=\lambda a$.

On each chamber of a fixed largest coordinate, the symmetric average is affine. Equality in convexity for a finite sum forces every summand, in particular the original $f$, to be affine on that chamber. The two forms on chambers $i,j$ differ by $\lambda_{ij}(x_i-x_j)$ since they agree on the common wall (which contains a relative neighborhood of a point where exactly these two coordinates tie for the largest value). Summing around any triple of chambers forces all $\lambda_{ij}$ equal, by independence of two coordinate differences on the affine span. Convexity fixes the sign. This proves the equality statement in Theorem~\ref{sharp}.\hfill$\square$

\subsection{Two restrictions on subdivisions}
We give two consequences for $\Delta_0>0$. The dual assertions apply for $\Delta_0<0$. For heights on a finite set $G$ spanning $P$ by convex hull, their lower roof at $x$ is the minimum of $\sum_{z\in G}p_z h_z$ over probabilities on $G$ of mean $x$.

\begin{corollary}[Exact lattice levels]\label{roof}
For $k\in\Z_{>0}$ put $G_k=P\cap k^{-1}\Z^n$. The infimum over nonaffine lower roofs on $G_k$ equals $\kappa_{\alpha,\beta}$ if and only if
\[
 N(r,n)=\operatorname{lcm}\left\{\frac{j}{\gcd(j,r)}:r\le j\le n\right\}
 \quad\text{divides }k .
\]
At every other level there is a strict gap. For $r\le n/2$, $N(r,n)=\operatorname{lcm}(1,\ldots,n)/r$. In particular heights on the bases alone always miss the optimum.
\end{corollary}
\begin{proof}
The roof map is $1$-Lipschitz in the supremum norm. Replacing heights by the values of their roof on the grid leaves the roof unchanged by convexity. The resulting height vectors form a closed cone invariant under addition of affine heights. Intersect this cone with the unit sphere in a complement to the affine subspace. The normalized set is compact and $I$ is strictly positive there, so a missing extremizer gives a strict gap.

The chamber $C_i=\{x\in P:x_i=\max_j x_j\}$ has vertices exactly $(r/j)\one_S$ for $i\in S$, $j=|S|\ge r$. Indeed put $t=x_i$. If two coordinates lie strictly between zero and $t$ they can be varied against each other. With only one such coordinate and $t<1$, vary the common maximum and compensate in that coordinate. If $t=1$, integrality of $r$ rules out a single fractional coordinate. Conversely each listed point is determined by its zero and tie equalities together with the total sum.

If all chamber vertices lie in $G_k$, sampling the maximum gives its exact roof by affine interpolation within each chamber. Conversely, suppose the roof equals the maximum. In any minimizing representation of a chamber vertex by grid points, every positive-weight point must satisfy $\max_j x_j=x_i$, hence belong to $C_i$. Extremality forces the vertex itself to lie on the grid. Theorem~\ref{sharp} now gives the stated condition $j\mid kr$ for every $r\le j\le n$. If $2r\le n$, each smaller positive integer has a multiple in $[r,n]$. This proves the simplification.
\end{proof}

\begin{proposition}[A gap independent of the grid]\label{walls}
Consider all nonaffine convex piecewise affine functions on $P$ whose interior walls are parallel to hyperplanes $x(S)=\mathrm{constant}$ for nonempty proper $S\subsetneq E$. The infimum of their weighted quotients is strictly larger than $\kappa_{\alpha,\beta}$, even with no bound on the number of pieces. This includes roofs of subdivisions into matroid polytopes.
\end{proposition}
\begin{proof}
Otherwise normalize a minimizing sequence $f_j$ by $f_j\ge0$, $f_j(b)=0$, $I(f_j)=1$. Its boundary integrals are bounded since the weights are positive. By \eqref{basic} there is a locally uniform interior limit $f$ along a subsequence, with $\int_P f\,dx=1$ by the collar estimate. By \eqref{strongsharp}, $\mathcal R(f_j)\to0$. For $0<s<t<1$ and $y\in\partial P$, convexity gives, writing $y_u=b+u(y-b)$,
\[
 0\le(s/t)f_j(y_t)-f_j(y_s)\le s f_j(y)-f_j(y_s).
\]
Integrate in $s\in(0,t)$ and $y$ with the weights of \eqref{coneslack}. The right side has integral tending to zero. Thus $f$ is homogeneous about $b$ by continuity, for each fixed $t$. It extends continuously to the boundary by $f(y)=2 f(y_{1/2})$. Since $f_j(y)\ge2 f_j(y_{1/2})$, the weighted boundary integral of $f$ is at most the lower limit of those of $f_j$. Hence $f$ attains the optimum.

On the tangent space $\one^\perp$ the distributional Hessians of the $f_j$ take values in the closed cone generated by $u_S^{\otimes2}$ with $u_S=\one_S-(|S|/n)\one$, $\varnothing\ne S\subsetneq E$. Indeed the gradient jump across a wall is a nonnegative multiple of its oriented normal. Pairing against a nonnegative compactly supported smooth function preserves this cone, as does passage to the distributional limit. But by Theorem~\ref{sharp}, near an interior point where just $i,j$ tie for the maximum, the limit Hessian is a positive multiple of $(e_i-e_j)^{\otimes2}$ times wall area. A rank-one positive semidefinite matrix can only be a positive sum of such matrices with the same image. No $u_S$ is parallel to this root, since the root has three coordinate values and $u_S$ has at most two. This is a contradiction. The final assertion follows from the rank inequalities for the full-dimensional cells.
\end{proof}

\begin{example}[Two exact answers for $\Delta(2,5)$]\label{d25}
From \eqref{truncated},
\[
 V=\frac{11}{24},\quad w(A)=\frac56,\quad H_*=\frac{79}{450},\qquad
 \kappa=\frac{1725}{869}.
\]
The lower facets have total area $5\cdot 2/3$, so $S=25/6$. Corollary~\ref{roof} gives first exact grid level $30$. Now restrict to roofs of matroid subdivisions with vertices among the bases. For such a subdivision any internal facet has a matroid with two rank-one components, no loops and no coloops. Its cell is the full product of the two rank-one simplices. Thus its wall is the full section $x_i+x_j=1$, up to taking the complementary set. Distinct such walls cannot cross in the relative interior, since their cells are faces of a polyhedral complex. Subtracting the positive slope jumps across each wall writes the roof, modulo an affine function, as a nonnegative sum of coordinate permutations of $g=(x_1+x_2-1)_+$. Conversely $g$ gives a matroid split. This also follows from the rank-two tree description \cite{SS}.

Writing $u=x_1+x_2$, direct slicing gives
\[
 I(g)=\frac12\int_1^2(u-1)(2-u)^3\,du=\frac1{40},\quad
 B_0(g)=\frac14,\qquad B_1(g)=\frac1{12}.
\]
Indeed the three nonzero lower contributions have density $(2-u)^2$ each and the two upper ones have density $(2-u)^2/2$ each. Consequently every nonaffine matroid roof has ratio
\[
 \frac{\DF(g)}{I(g)}=\frac{40}{3}-\frac{100}{11}=\frac{140}{33}
   >\frac{1725}{869}.
\]
The restriction to matroidal degenerations changes a sharp quantitative invariant even on five elements.
\end{example}

\section{Further questions}

The split classification reduces an analytic existence problem to the inclusion probabilities of elements in a random basis. Proposition~\ref{k4} shows that this reduction does not persist under $2$-sums. A more precise question is whether a fixed number of initial lattice levels suffices for the \emph{unweighted Gorenstein} class. Theorem~\ref{logpairs} concerns a change of boundary weights and leaves that question open. In each fixed dimension, ordinary polynomial interpolation gives a dimension-dependent bound.

A second question concerns balance outside the anticanonical class. Does $\barx(\nu)=\barx(\mu)$ force uniform stability on every matroid base polytope? The two coordinate facet families of a hypersimplex can be controlled separately by conditioning on the largest coordinate. General matroids have no comparable ordering of the facets. The linear program of Theorem~\ref{lpthm} gives a way to search for a balanced counterexample with a negative test.

Finally, Theorem~\ref{main} produces many positive tensors. Finding one for which $H^{-1}$ is locally a Hessian imposes the additional differential constraints $\partial_k(H^{-1})_{ij}=\partial_i(H^{-1})_{kj}$. Proposition~\ref{nonint} shows why solving these equations would require a different choice of boundary behavior. The face-preserving solution of Proposition~\ref{facefield} gives one starting point.

\subsection*{Reproducibility}
The ancillary files contain four Python scripts with exact arithmetic and reference outputs. The script \texttt{verify.py} checks the rank-size distributions for ranks three through eight, the polynomial in Proposition~\ref{k4}, the V\'amos obstruction and the two ratios in Example~\ref{d25}. Starting from the bases, \texttt{polytope\_audit.py} independently computes the moments by coning facets to a vertex. Each nonconstant restricted rank normal used there is primitive because an exchange edge changes its value by one. The script \texttt{fiber\_audit.py} enumerates the rank-three matroids on six elements and checks the eight-element example. Finally, \texttt{sharp\_audit.py} checks 544 weighted quotients for $4\le n\le35$ via ordered spacings and \cite[Theorem 2.2]{Las}. The general proofs do not rely on these finite checks.

\subsection*{Use of generative AI}
OpenAI's ChatGPT was used extensively to develop mathematical arguments, formulate and revise proofs, search the literature, draft the text, and write and test the accompanying code.

\end{document}